\documentclass[leqno,12pt]{amsart}
\usepackage{amssymb}
\usepackage{amsmath}
\usepackage{enumerate}
\usepackage{amsfonts}
\usepackage{hyperref}
\usepackage{mathrsfs}
\usepackage{tikz}
\usetikzlibrary{arrows.meta}

\usepackage[headheight=18pt, top=20mm, bottom=20mm, left=22mm, right=22mm]{geometry}

\usepackage{tikz}
\usepackage{pgfplots}
\pgfplotsset{compat=1.18}

\definecolor{darkgreen}{RGB}{45, 119, 75}

\newtheorem{theorem}{Theorem}[section]
\newtheorem{corollary}[theorem]{Corollary}
\newtheorem{lemma}[theorem]{Lemma}
\newtheorem{proposition}[theorem]{Proposition}

\numberwithin{equation}{section}

\hypersetup{
    colorlinks=true,
    linkcolor= blue,
    citecolor =cyan,
    urlcolor = teal,
}

\makeatletter
\@ifundefined{c@part}{\newcounter{part}}{}

\renewcommand\part{%
  \@ifstar{\@spart}{\@part}%
}

\def\@part#1{%
  \refstepcounter{part}%
  \addcontentsline{toc}{part}{\protect\numberline{\thepart}#1}%
  \par\vspace{1\bigskipamount}
  \begin{center}%
    \normalfont\large\bfseries Part\ \thepart\quad #1%
  \end{center}%
  \vspace{1\bigskipamount}%
  \@afterheading
}

\def\@spart#1{%
  \addcontentsline{toc}{part}{#1}%
  \par\vspace{1\bigskipamount}
  \begin{center}%
    \normalfont\large\bfseries #1%
  \end{center}%
  \vspace{1\bigskipamount}%
  \@afterheading
}
\makeatother
  
\begin{document}

\title[Higher-order Riesz transforms based on mixed-type derivatives]
{Higher-order Riesz transforms based on mixed-type derivatives and Sobolev embeddings\\ in the context of Dunkl operators}

\begin{abstract}
Let $\Delta_k$ be the Dunkl Laplacian on $\mathbb R^N$  associated with a finite
reduced root system and a nonnegative multiplicity function $k$ and $dw$ be the associated measure. 
We prove that for every positive integer $m$, $\sum_{|\beta|=m} \|\partial^\beta f\|_{L^p(dw)}\leq C_{m,p} \|(-\Delta_k)^{m/2}f\|_{L^p(dw)}$  for $f\in\mathcal S(\mathbb R^N)$, $1<p<\infty$, where $\partial^\beta$ denotes an ordinary partial derivative. To this end, we study  the operators
$\partial^\beta(-\Delta_k)^{-|\beta|/2}$, initially defined
on a subspace $\mathcal D$ that is dense in $L^p(dw)$, and show that they extend to bounded operators on $L^p(dw)$. 
These operators also satisfy weak type $(1,1)$ estimates. We also show that, for every positive integer $m$
and every $1<p<\infty$, the reverse inequality fails
for a suitable choice of the multiplicity function $k$.
The proofs of the inequalities use Dunkl heat kernel estimates and the
Cotlar--Knapp--Stein lemma.
As a~consequence, for every integer $m\geq1$ and
$1<p<\infty$, the Sobolev space defined by
$(I-\Delta_k)^{m/2}$ on $L^p(dw)$ embeds continuously into
the weighted Sobolev space defined by ordinary derivatives
in $L^p(dw)$.
\end{abstract}

\author[Jacek Dziubański]{Jacek Dziubański}
\author[Agnieszka Hejna-Łyżwa]{Agnieszka Hejna-Łyżwa}



\address{Jacek Dziubański, Uniwersytet Wroc\l awski,
Instytut Matematyczny,
Pl. Grunwaldzki 2,
50-384 Wroc\l aw,
Poland}
\email{jdziuban@math.uni.wroc.pl}

\address{Agnieszka Hejna-Łyżwa, Uniwersytet Wroc\l awski,
Instytut Matematyczny,
Pl. Grunwaldzki 2,
50-384 Wroc\l aw,
Poland}
\email{hejna@math.uni.wroc.pl}

\maketitle

\section{Introduction}

The purpose of this paper is to compare two notions
of Sobolev regularity in the rational Dunkl setting:
one defined by ordinary partial derivatives and the other
by powers of the Dunkl Laplacian.
We prove that, for every positive integer $m$ and
$1<p<\infty$, the latter controls all ordinary partial
derivatives of order $m$ in $L^p(dw)$.
We also show that, for every positive integer $m$
and every $1<p<\infty$, the converse fails for a suitable
choice of the multiplicity function.

Let $R\subset\mathbb R^N$ be a finite reduced root system,
let $G$ be the associated reflection group, and let
$k:R\to[0,\infty)$ be a $G$-invariant multiplicity function.
We consider the measure
\[
    dw(\mathbf{x})
    =
    \prod_{\alpha\in R}
    |\langle\mathbf{x},\alpha\rangle|^{k(\alpha)}
    \,d\mathbf{x}.
\]
The Dunkl operators associated with $R$ and $k$ are given by
\[
    T_jf(\mathbf{x})
    =
    \partial_jf(\mathbf{x})
    +
    \sum_{\alpha\in R}
    \frac{k(\alpha)}{2}\alpha_j
    \frac{f(\mathbf{x})-f(\sigma_\alpha(\mathbf{x}))}
         {\langle\mathbf{x},\alpha\rangle},
    \qquad j=1,\ldots,N,
\]
where $\sigma_\alpha$ is the reflection in $\alpha^\perp$.
The corresponding Dunkl Laplacian is
$\Delta_k=\sum_{j=1}^N T_j^2$.
Fractional powers of $-\Delta_k$ are defined by the Dunkl
transform, as recalled in the preliminaries.

Let $1<p<\infty$. One of our  main results asserts that for every nonnegative
multiplicity function $k$ and every positive integer $m$, there is a constant $C_{p,m,k}$ such that 
\begin{equation}
    \label{eq:main-Lp-bound}
   \sum_{|\beta|=m}  \|\partial^\beta f\|_{L^p(dw)}
    \leq C_{p,m,k}
    \|(-\Delta_k)^{m/2}f\|_{L^p(dw)},
    \qquad f\in\mathcal S(\mathbb R^N).
\end{equation}
The case $m=1$ of~\eqref{eq:main-Lp-bound}
provides, up to a multiplicative constant, an affirmative
answer to an open question posed by
Velicu~\cite[Section~6]{VelicuSobolev}, who asked whether
the inequality
\begin{equation}\label{eq:L2Velicu}\|\nabla f\|_{L^2(dw)}\leq \|\nabla_kf\|_{L^2(dw)},\quad f\in C_c^\infty (\mathbb R^N)
\end{equation}
(proved  \cite[Lemma 3.2]{VelicuSobolev}) extends to the $L^p(dw)$-norms for $1<p<\infty$. Here $\nabla$ and $\nabla_k$ denote the classical gradient and the Dunkl gradient, respectively. 
Indeed, by the Dunkl transform,
\[
    (-\Delta_k)^{1/2}f
    =
    -\sum_{j=1}^N
    \bigl(T_j(-\Delta_k)^{-1/2}\bigr)(T_jf)
    \quad \text{for } f\in \mathcal{S}(\mathbb{R}^N), 
\]
where $T_j(-\Delta_k)^{-1/2}$ denotes the $j$-th Dunkl
Riesz transform,  and the equality is understood, e.g., in $L^2(dw)$. Since these transforms are bounded on
$L^p(dw)$ and $T_jf\in\mathcal S(\mathbb R^N)$ for $f\in\mathcal S(\mathbb R^N)$, we obtain
\begin{equation}\label{eq:laplacian-gradient}
    \|(-\Delta_k)^{1/2}f\|_{L^p(dw)}
    \leq C_{p,k}\sum_{j=1}^N\|T_jf\|_{L^p(dw)}
    \leq C'_{p,k}\|\nabla_k f\|_{L^p(dw)}, \quad f\in \mathcal{S}(\mathbb{R}^N).
\end{equation}
Together with~\eqref{eq:main-Lp-bound} for $m=1$,
this proves 
\begin{equation}\label{eq:nabla-nabla_k}
\|\nabla f\|_{L^p(dw)}\leq C_{p,k}\|\nabla_kf\|_{L^p(dw)},\quad f\in \mathcal S(\mathbb R^N).
\end{equation} 
Inequality~\eqref{eq:nabla-nabla_k}, proved above,  holds with a multiplicative 
constant $C_{p,k}$ for every $1<p<\infty$.
However, the inequality with constant one, as originally
asked for in~\cite[Section~6]{VelicuSobolev},
fails in general. A counterexample is given in Section~\ref{sec:return}.

In order to prove \eqref{eq:main-Lp-bound}, for $\beta\in\mathbb N_0^N$ with $|\beta|\geq1$, we study the operator 
\[\partial^\beta(-\Delta_k)^{-|\beta|/2}\] 
and prove that  there is a
constant $C_{\beta,p}>0$ such that
\[
    \|\partial^\beta(-\Delta_k)^{-|\beta|/2}f\|_{L^p(dw)}
    \leq C_{\beta,p}\|f\|_{L^p(dw)},
    \qquad f\in\mathcal D,
\]
where $\mathcal D$ is defined in~\eqref{eq:Riesz-core}.
Since $\mathcal D$ is dense in $L^p(dw)$, 
this operator has a unique bounded extension
to $L^p(dw)$, denoted by $\mathcal R_{\beta,p}$.
Moreover, $\mathcal R_{\beta,2}$ satisfies weak type $(1,1)$
estimates.

Let $H_{\Delta_k}^{m,p}$ and $W_{k,\partial}^{m,p}$
be the completions of $\mathcal S(\mathbb R^N)$
with respect to the norms
\[
    \|(I-\Delta_k)^{m/2}f\|_{L^p(dw)}
    \quad\text{and}\quad
    \left(
        \sum_{|\beta|\leq m}
        \|\partial^\beta f\|_{L^p(dw)}^p
    \right)^{1/p},
\]
respectively; see Subsection~\ref{subsec:weighted-sobolev}.
Then Theorem~\ref{thm:sobolev-inclusion} gives
\begin{equation}\label{eq:intro_inclusion}
    H_{\Delta_k}^{m,p}\hookrightarrow W_{k,\partial}^{m,p},
    \qquad
    \|f\|_{W_{k,\partial}^{m,p}}
    \leq C_{m,p,k}\|f\|_{H_{\Delta_k}^{m,p}}.
\end{equation}
This is a consequence of the estimates for ordinary
derivatives and approximation in the graph norm of
$(I-\Delta_k)^{m/2}$.
The same estimates imply that
$\partial^\beta(I-\Delta_k)^{-s/2}$ extends to a bounded
operator on $L^{p}(dw)$ whenever $s\geq|\beta|$.

The reverse inclusion does not hold in general.
In Theorem~\ref{thm:sobolev-strict}, we prove that,
for every nonempty reduced root system, every integer
$m\geq1$, and every $1<p<\infty$,
\[
    H^{m,p}_{\Delta_k}\subsetneq W_{k,\partial}^{m,p}
\]
provided that $k(\alpha)=(mp-1)/2$ on one $G$-orbit
of roots. The multiplicities on all remaining root orbits
may be arbitrary nonnegative numbers.

The proof gives functions $f_n\in C_c^\infty(\mathbb R^N)$
such that
\[
    \|f_n\|_{W_{k,\partial}^{m,p}}\leq Cn^{1/p-1},
    \qquad
    \|f_n\|_{H^{m,p}_{\Delta_k}}\geq cn^{1/p}.
\]

This is in contrast to the corresponding estimate
in $L^\infty$. Indeed, for every nonnegative multiplicity
function $k$ and every positive integer $m$, we have
\begin{equation}\label{eq:infty}
    \sum_{|\beta|=m}\|T^\beta f\|_{L^\infty}
    \leq C_{m,k}
    \sum_{|\beta|=m}\|\partial^\beta f\|_{L^\infty},
    \qquad f\in\mathcal S(\mathbb R^N).
\end{equation}
The situation is different for finite $p$.
Our counterexample shows that, for every $1<p<\infty$,
the analogue of~\eqref{eq:infty} in $L^p(dw)$ fails
for a suitable choice of the multiplicity function $k$,
whereas the reverse inequality
\[
    \sum_{|\beta|=m}\|\partial^\beta f\|_{L^p(dw)}
    \leq C_{m,p,k}
    \sum_{|\beta|=m}\|T^\beta f\|_{L^p(dw)}
\]
holds for every $1<p<\infty$ and every nonnegative
multiplicity function $k$.
Indeed, for even $m$, this follows directly
from~\eqref{eq:main-Lp-bound} and the identity
$\Delta_k=\sum_{j=1}^N T_j^2$.
For  $m=2\ell+1$, 
we write 
\[
\begin{aligned}
\|(-\Delta_k)^{m/2}f\|_{L^p(dw)}
&=\|(-\Delta_k)^{1/2}(-\Delta_k)^\ell f\|_{L^p(dw)}\leq C_{p,k}\sum_{j=1}^N
\|T_j(-\Delta_k)^\ell f\|_{L^p(dw)},
\end{aligned}
\]
where in the inequality we have used~\eqref{eq:laplacian-gradient}.

In the classical case $k=0$, the $L^p$ boundedness,
$1<p<\infty$, and weak type $(1,1)$ estimates for the
higher-order Riesz transforms
$\partial^\beta(-\Delta)^{-|\beta|/2}$
follow from H\"ormander's multiplier theorem. In the Dunkl setting, the same argument
applies to
\[
    T_1^{\beta_1}\cdots T_N^{\beta_N}
    (-\Delta_k)^{-|\beta|/2},
\]
since the Dunkl transform takes $T_j$ to multiplication
by $i\xi_j$. This argument does not apply to the operators
considered here. Ordinary derivatives are not, in general,
diagonalized by the Dunkl transform, and they do not commute
with the Dunkl Laplacian. In particular, unlike the Riesz transforms associated
with Dunkl derivatives, the higher-order Riesz transforms
considered here cannot, in general, be obtained
by composing the corresponding first-order transforms.
Thus, the estimates of arbitrary order do not follow
by a direct iteration of the first-order estimates.
We briefly describe other difficulties in the proofs.
Let $H_t=e^{t\Delta_k}$. The positive integral representation
of the heat kernel gives
\[
    \|\partial^\beta H_t\|_{L^2(dw)\to L^2(dw)}
    \leq C_\beta t^{-|\beta|/2}.
\]
However, inserting this estimate into the heat semigroup
representation of
$\partial^\beta(-\Delta_k)^{-|\beta|/2}$ leads to
the divergent integral $\int_0^\infty dt/t$.
We therefore divide the integral into a sum of integrals over dyadic intervals 
and prove almost orthogonality estimates for the operators
$S_j$ defined in~\eqref{eq:riesz-dyadic-pieces}.

The main difficulty occurs in estimating $S_i^*S_j$.
The formal adjoints of ordinary derivatives in $L^2(dw)$
have coefficients that  are singular on the reflection
hyperplanes corresponding to positive multiplicities.
We separate a neighborhood of these hyperplanes
from its complement. Near the hyperplanes, we exploit the smallness of the $L^2(dw)$-norm of the heat semigroup localized to a thin neighbourhood of the hyperplanes.
Away from them, we estimate the adjoints of ordinary
derivatives after inserting suitable cutoff functions.
Combining these estimates yields the required
almost orthogonality. The Cotlar--Knapp--Stein lemma yields the strong $L^2(dw)$ convergence of the series $\sum_j S_j$.  Then, the $L^p(dw)$ and weak type $(1,1)$ bounds follow from the analysis of the associated integral kernel combined with Calder\'on-Zygmund techniques.
Estimates for the Dunkl heat kernel and its ordinary
derivatives (see~\cite{ADH-JFAA,DHHeat}) play a crucial
role both in the proof of almost orthogonality and in
the estimates of the integral kernels.

The counterexample is local near a point of a single
reflection hyperplane. In a neighbourhood of such a point, when
$k(\alpha)=(mp-1)/2$, the density of $dw$ is comparable
to $|u|^{mp-1}$, where $u$ is the normal coordinate
to the hyperplane $\alpha^\perp$.
We use functions which are odd with respect to the
reflection $\sigma_\alpha$ and whose normal profiles
are cut off on a logarithmic scale. Their ordinary derivatives of
order $m$ are small in the weighted norm, whereas the
corresponding iterated Dunkl derivative has a nonzero
leading term of order $u^{-m}$.
The remaining reflection terms may move the support
to other balls in the same $G$-orbit. We control these
terms simultaneously on the orbit balls and show that
they give an error of lower order.

We now place these results in the context of earlier
work. The classical theory of Riesz transforms and
their relation to differentiability and potential spaces
is presented in Stein's monograph~\cite{SteinSI}.
Dunkl introduced the differential-difference operators
associated with finite reflection groups in~\cite{Dunkl}. The Riesz transforms $T_j(-\Delta_k)^{-1/2}$, defined using Dunkl derivatives,
have been studied by several authors. Amri and Sifi
proved their boundedness on $L^p(dw)$ for
$1<p<\infty$ in~\cite{AmriSifi}.
Harmonic analysis operators, including Riesz transforms,
in the Dunkl and Bessel settings associated with
$\mathbb Z_2^N$ were considered by Castro and
Szarek~\cite{CastroSzarek}.

Higher-order Riesz transforms involving ordinary
derivatives also occur in the Bessel setting.
Betancor, Castro, and Nowak~\cite{BCN}
proved boundedness results for these operators on
the positive orthant with product power weights.
This setting is related to the restriction of the
Dunkl Laplacian for $\mathbb Z_2^N$ to functions
which are even in each variable. The present paper
treats ordinary derivatives on
$L^p(dw)$,  for arbitrary finite reflection groups,
without imposing invariance or parity conditions
on the functions.

The relation between higher-order Riesz transforms,
fractional powers of an operator, and the corresponding
Sobolev spaces has been studied in several settings.
For Laguerre expansions, Graczyk, Loeb, L\'opez, Nowak,
and Urbina~\cite{GLLNU} considered different notions
of Sobolev regularity and investigated their relation
to potential spaces. The choice of derivatives and its consequences for
Riesz transforms and Sobolev spaces were also studied
by Langowski and Nowak~\cite{LangowskiNowak} in the
Fourier--Bessel setting. These questions are relevant
here, since we compare ordinary derivatives with
regularity defined by the Dunkl Laplacian. For Schr\"odinger operators $A=-\Delta+P$ on $\mathbb R^N$
with a nonnegative polynomial potential $P\not\equiv0$,
it was proved in~\cite[Theorem~4.4]{DziubanskiPolynomial}
that $\partial^\beta A^{-(|\beta|+|\gamma|)/2}\partial^\gamma$
is a Calder\'on--Zygmund operator for all multi-indices
$\beta$ and $\gamma$.
For Sobolev spaces associated with the harmonic oscillator,
see also Bongioanni and Torrea~\cite{BongioanniTorrea}. Related estimates involving singular weights and
Dunkl derivatives, including Hardy and Rellich
inequalities, were studied by Velicu~\cite{VelicuHardy}.

A related comparison of notions of regularity was
obtained in~\cite{DHLipschitz}.
The authors proved that the inhomogeneous Lipschitz spaces
defined by the Dunkl--Poisson semigroup coincide with
the classical Lipschitz spaces. Their results also
include mapping properties of Bessel-type potentials
on that scale.
Here we compare the Sobolev spaces defined by powers
of the Dunkl Laplacian with those defined by ordinary
derivatives in $L^p(dw)$, $1<p<\infty$, at integer
orders of differentiability.
In contrast to the Lipschitz case, the corresponding weighted
Sobolev spaces need not coincide.

The paper is organized as follows. We first recall
the necessary facts about Dunkl operators and the heat
semigroup. In Section~\ref{subsec:domains-sobolev},
we collect basic properties of fractional powers of
the Dunkl Laplacian and define the Sobolev spaces.
In Section~\ref{sec:riesz-problem}, we state our main results,
whose proofs are given in Sections~\ref{sec:proof_L2}
and~\ref{sec:ordinary-riesz-lp}.
In Section~\ref{sec:embeddings}, we establish the Sobolev
embedding. In Section~\ref{sec:failure}, we construct a counterexample
to the reverse inclusion for $1<p<\infty$.
Finally, in Section~\ref{sec:return}, we return to
Velicu's question and show that the constant in
\eqref{eq:nabla-nabla_k} cannot in general be taken
to be $1$.
\section{Preliminaries}
\label{sec:preliminaries}

In this section, we recall the notation and basic facts
concerning Dunkl operators which will be used throughout
the paper. For general accounts of Dunkl theory, we refer
the reader to~\cite{Anker,Roesler3}. Further analytic
properties of the associated kernels and semigroups
can be found in~\cite{ADH-JFAA,DHHeat}.

Throughout the paper, $C>0$ denotes a constant which may change
from line to line. Unless otherwise stated, constants may
depend on the root system, the multiplicity function, and
the orders of the derivatives, but not on the functions.

\subsection{Root systems and the associated measure}

We consider the Euclidean space $\mathbb R^N$ with the scalar
product $\langle\cdot,\cdot\rangle$ and the norm $\|\cdot\|$.
For $\alpha\in\mathbb R^N\setminus\{0\}$, let
\begin{equation}\label{eq:reflection}
 \sigma_\alpha(\mathbf{x})
 =
 \mathbf{x}
 -2\frac{\langle\alpha,\mathbf{x}\rangle}{\|\alpha\|^2}
 \alpha
\end{equation}
denote the reflection with respect to the hyperplane
$\alpha^\perp$.

Let $R\subset\mathbb R^N\setminus\{0\}$ be a finite reduced
root system. Thus
\[
 R\cap\mathbb R\alpha=\{\alpha,-\alpha\},
 \qquad
 \sigma_\alpha(R)=R
 \quad\text{for every }\alpha\in R.
\]
Let $G$ be the finite group generated by the reflections
$\sigma_\alpha$, $\alpha\in R$. 
Then 
\begin{equation}\label{eq:G-acts}
    \tau\sigma_\alpha \tau^{-1}=\sigma_{\tau(\alpha)} \quad \text{for } \tau\in G \ \text{and } \alpha \in R
\end{equation}
(see e.g.~\cite[p.96]{Roesler3}).
A multiplicity function is a $G$-invariant function
$k:R\to[0,\infty)$. We associate with $R$ and $k$ the measure
\begin{equation}\label{eq:dunkl-measure}
 dw(\mathbf{x})=w(\mathbf{x})\,d\mathbf{x},
 \qquad
 w(\mathbf{x})
 =
 \prod_{\alpha\in R}
 |\langle\alpha,\mathbf{x}\rangle|^{k(\alpha)}.
\end{equation}
Factors corresponding to $k(\alpha)=0$ are omitted.
The measure $dw$ is $G$-invariant. Its homogeneous dimension is
\begin{equation}\label{eq:homogeneous-dimension}
 \mathbf{N}
 =
 N+\sum_{\alpha\in R}k(\alpha).
\end{equation}
Then
\[
 w(tA)=t^{\mathbf{N}}w(A),
 \qquad t>0,
\]
for every measurable set $A\subseteq\mathbb R^N$, where
$w(A)=\int_A dw(\mathbf{x})$.

For $\mathbf{x}\in\mathbb R^N$ and $r>0$, let $
 B(\mathbf{x},r)
 =
 \{\mathbf{y}\in\mathbb R^N:
       \|\mathbf{x}-\mathbf{y}\|<r\}$.
We will use the following estimate for the measure of
Euclidean balls; see~\cite{ADH-JFAA,DHHeat}:
\begin{equation}\label{eq:volume-comparison}
 w(B(\mathbf{x},r))
 \asymp
 r^N
 \prod_{\alpha\in R}
 \bigl(
 |\langle\alpha,\mathbf{x}\rangle|+r\|\alpha\|
 \bigr)^{k(\alpha)},
\end{equation}
with constants independent of $\mathbf{x}$ and $r$.
Consequently, for $0<r\leq r'$, we have
\begin{equation}\label{eq:volume-growth}
 C^{-1}\left(\frac{r'}r\right)^N
 \leq
 \frac{w(B(\mathbf{x},r'))}{w(B(\mathbf{x},r))}
 \leq
 C\left(\frac{r'}r\right)^{\mathbf{N}}.
\end{equation}
In particular, $dw$ is a doubling measure.

We shall also use the distance between the orbits of
$\mathbf{x}$ and $\mathbf{y}$,
\begin{equation}\label{eq:orbit-distance}
 d(\mathbf{x},\mathbf{y})
 =
 \min_{\sigma\in G}
 \|\mathbf{x}-\sigma(\mathbf{y})\|.
\end{equation}
Note that
\[
 \{\mathbf{y}:d(\mathbf{x},\mathbf{y})<r\}
 =
 \bigcup_{\sigma\in G}B(\sigma(\mathbf{x}),r).
\]

\subsection{Dunkl operators and the Dunkl transform}

The differential-difference operators associated with
a finite reflection group were introduced by Dunkl
in~\cite{Dunkl}. For $\xi\in\mathbb R^N$, the Dunkl operator in the direction
$\xi$ is defined by
\begin{equation}\label{eq:dunkl-operator}
 T_\xi f(\mathbf{x})
 =
 \partial_\xi f(\mathbf{x})
 +
 \sum_{\alpha\in R}
 \frac{k(\alpha)}{2}\langle\alpha,\xi\rangle
 \frac{f(\mathbf{x})-f(\sigma_\alpha(\mathbf{x}))}
      {\langle\alpha,\mathbf{x}\rangle}.
\end{equation}
For smooth functions, the quotients in
\eqref{eq:dunkl-operator} extend smoothly across the
corresponding hyperplanes. We write $T_j=T_{e_j}$, where
$e_1,\ldots,e_N$ is the standard orthonormal basis of
$\mathbb R^N$.

The operators $T_\xi$ commute and preserve
$\mathcal S(\mathbb R^N)$ (see~\cite{Dunkl,Roesler3}). Moreover, for
$f,g\in\mathcal S(\mathbb R^N)$,
\begin{equation}\label{eq:dunkl-integration-by-parts}
 \int_{\mathbb R^N}
 T_\xi f(\mathbf{x})\overline{g(\mathbf{x})}\,dw(\mathbf{x})
 =
 -\int_{\mathbb R^N}
 f(\mathbf{x})\overline{T_\xi g(\mathbf{x})}\,dw(\mathbf{x}).
\end{equation}

For a multi-index $\beta\in\mathbb N_0^N$, we write
\[
 |\beta|=\beta_1+\cdots+\beta_N,
 \qquad
 \partial^\beta
 =\partial_1^{\beta_1}\cdots\partial_N^{\beta_N},
 \qquad
 T^\beta=T_1^{\beta_1}\cdots T_N^{\beta_N}.
\]
Thus $\partial^\beta$ denotes ordinary derivatives, whereas
$T^\beta$ denotes Dunkl derivatives.

For fixed $\mathbf{y}\in\mathbb R^N$, the Dunkl kernel
$E(\mathbf{x},\mathbf{y})$ is a unique analytic solution of
\[
 T_\xi E(\cdot,\mathbf{y})(\mathbf{x})
 =
 \langle\xi,\mathbf{y}\rangle E(\mathbf{x},\mathbf{y}),
 \qquad
 E(0,\mathbf{y})=1,
 \qquad \xi\in\mathbb R^N.
\]
It extends holomorphically to
$\mathbb C^N\times\mathbb C^N$.

For $f\in L^1(dw)$, its Dunkl transform is given by
\begin{equation}\label{eq:dunkl-transform}
 \mathcal F_kf(\xi)
 =
 c_k^{-1}\int_{\mathbb R^N}
 f(\mathbf{x})E(-i\xi,\mathbf{x})\,dw(\mathbf{x}),
\end{equation}
where
\begin{equation}\label{eq:ck}
 c_k
 =
 \int_{\mathbb R^N}
 e^{-\|\mathbf{x}\|^2/2}\,dw(\mathbf{x}).
\end{equation}
The Dunkl transform was introduced in \cite{D5} and was thoroughly studied
in~\cite{dJ1}. With the normalization adopted here,
it extends to a unitary operator on $L^2(dw)$ and is
a topological automorphism of $\mathcal S(\mathbb R^N)$. In particular,
\begin{equation}\label{eq:Plancherel}
    \|\mathcal F_kf\|_{L^2(dw)}=\|f\|_{L^2(dw)}.
\end{equation} Its inverse on $\mathcal S(\mathbb R^N)$ is
\[
 \mathcal F_k^{-1}g(\mathbf{x})
 =
 c_k^{-1}\int_{\mathbb R^N}
 g(\xi)E(i\xi,\mathbf{x})\,dw(\xi).
\]
For $f\in\mathcal S(\mathbb R^N)$, we have
\begin{equation}\label{eq:transform-dunkl-derivative}
 \mathcal F_k(T_jf)(\xi)
 =
 i\xi_j\mathcal F_kf(\xi).
\end{equation}

We shall use the following consequence of the H\"ormander
multiplier theorem for the Dunkl transform~\cite{DH-JFA}.
Let $a\in C^\infty(\mathbb R^N\setminus\{ 0\})$.
Suppose that, for every $\gamma\in\mathbb N_0^N$,
\begin{equation}\label{eq:multiplier-annulus}
    \sup_{t>0}\,
    \sup_{1/2\leq\|\xi\|\leq2}
    \bigl|\partial_\xi^\gamma[a(t\xi)]\bigr|<\infty.
\end{equation}
Then the operator
\[
    f\longmapsto\mathcal F_k^{-1}(a\,\mathcal F_k f),
\]
defined on $L^2(dw)$, is of weak type $(1,1)$ and
extends from $L^2(dw)\cap L^p(dw)$ to a bounded operator
on $L^p(dw)$ for every $1<p<\infty$.

\subsection{The Dunkl Laplacian}

The Dunkl Laplacian is defined on $\mathcal S(\mathbb R^N)$ by
\begin{equation}\label{eq:dunkl-laplacian}
 \Delta_k=\sum_{j=1}^N T_j^2.
\end{equation}
For smooth functions, it has the form
\begin{equation}\label{eq:dunkl-laplacian-explicit}
 \begin{split}
 \Delta_kf(\mathbf{x})
 ={}&\Delta f(\mathbf{x})+2\sum_{\alpha\in R}\frac{k(\alpha)}{2}
 \left(
 \frac{\langle\alpha,\nabla f(\mathbf{x})\rangle}
      {\langle\alpha,\mathbf{x}\rangle}
 -
 \frac{\|\alpha\|^2}{2}
 \frac{f(\mathbf{x})-f(\sigma_\alpha(\mathbf{x}))}
      {\langle\alpha,\mathbf{x}\rangle^2}
 \right).
 \end{split}
\end{equation}
The expression in parentheses is understood by its smooth
extension across $\alpha^\perp$.

We use the same notation $-\Delta_k$ for its nonnegative
self-adjoint realization on $L^2(dw)$. It is given by
\begin{equation}\label{eq:L-transform}
 (-\Delta_k)f
 =
 \mathcal F_k^{-1}
 \bigl(\|\xi\|^2\mathcal F_kf(\xi)\bigr),
\end{equation}
with the domain
\[
 \operatorname{Dom}_2(-\Delta_k)
 =
 \left\{
 f\in L^2(dw):
 \|\xi\|^2\mathcal F_kf(\xi)\in L^2(dw)
 \right\}.
\]

\subsection{The heat semigroup}

The Dunkl heat semigroup $H_t=e^{t\Delta_k}$, $t>0$, satisfies
\begin{equation}\label{eq:heat-transform}
 \mathcal F_k(H_tf)(\xi)
 =
 e^{-t\|\xi\|^2}\mathcal F_kf(\xi).
\end{equation}
The operators $H_t$ are self-adjoint contractions on
$L^2(dw)$ and $H_tH_s=H_{t+s}$.

The integral representation of $H_t$ is
\begin{equation}\label{eq:heat-operator}
 H_tf(\mathbf{x})
 =
 \int_{\mathbb R^N}
 h_t(\mathbf{x},\mathbf{y})f(\mathbf{y})\,dw(\mathbf{y}),
\end{equation}
where
\begin{equation}\label{eq:heat-kernel}
 h_t(\mathbf{x},\mathbf{y})
 =
 c_k^{-1}(2t)^{-\mathbf{N}/2}
 \exp\left(
 -\frac{\|\mathbf{x}\|^2+\|\mathbf{y}\|^2}{4t}
 \right)
 E\left(
 \frac{\mathbf{x}}{\sqrt{2t}},
 \frac{\mathbf{y}}{\sqrt{2t}}
 \right).
\end{equation}
The Dunkl heat semigroup and its Markov properties
are discussed in~\cite{RV1998,Roesler3}. The heat kernel is smooth, positive, and symmetric. Moreover,
\begin{equation}\label{eq:heat-mass}
 \int_{\mathbb R^N}
 h_t(\mathbf{x},\mathbf{y})\,dw(\mathbf{y})=1.
\end{equation}

We shall use the positive integral representation
\begin{equation}\label{eq:heat-positive-representation}
 h_t(\mathbf{x},\mathbf{y})
 =
 c_k^{-1}(2t)^{-\mathbf{N}/2}
 \int_{\mathbb R^N}
 \exp\left(
 -\frac{
 \|\mathbf{x}\|^2+\|\mathbf{y}\|^2
 -2\langle\mathbf{x},\eta\rangle
 }{4t}
 \right)\,d\mu_{\mathbf{y}}(\eta),
\end{equation}
where $\mu_{\mathbf{y}}$ is a probability measure supported
in the convex hull of $G\mathbf{y}$ (see ~\cite{RoslerPositivity,Roesler-product}). 

We also use the following Gaussian upper bound for
the heat kernel, which follows from the estimates in  \cite[Theorem 3.1]{DH-Studia}
(see also ~\cite{ADH-JFAA,DHHeat}):
\begin{equation}\label{eq:heat_euclidean_decay}
    h_t(\mathbf{x},\mathbf{y})
    \leq
    \frac{C}{w(B(\mathbf{x},\sqrt t))}
    \exp\left(-c\frac{d(\mathbf{x},\mathbf{y})^2}{t}\right)
    \left(1+\frac{\|\mathbf{x}-\mathbf{y}\|}{\sqrt t}\right)^{-2},
\end{equation}
Moreover, for every $\alpha,\gamma\in\mathbb N_0^N$, there are
constants $C_{\alpha,\gamma},c>0$ such that
\begin{equation}\label{eq:heat-mixed-domination}
    |\partial_{\mathbf{x}}^\alpha
      \partial_{\mathbf{y}}^\gamma h_t(\mathbf{x},\mathbf{y})|
    \leq C_{\alpha,\gamma}
       t^{-(|\alpha|+|\gamma|)/2}h_{2t}(\mathbf{x},\mathbf{y}),
\end{equation}
and
\begin{equation}\label{eq:heat-mixed-euclidean}
\begin{split}
    |\partial_{\mathbf{x}}^\alpha
      \partial_{\mathbf{y}}^\gamma h_t(\mathbf{x},\mathbf{y})|
    &\leq
    \frac{C_{\alpha,\gamma}t^{-(|\alpha|+|\gamma|)/2}}
         {w(B(\mathbf{x},\sqrt t))}
    \exp\left(-c\frac{d(\mathbf{x},\mathbf{y})^2}{t}\right)
    \left(1+\frac{\|\mathbf{x}-\mathbf{y}\|}{\sqrt t}\right)^{-2}.
\end{split}
\end{equation}
Estimate~\eqref{eq:heat-mixed-domination} follows from
the proof of~\cite[Theorem~4.1(d)]{ADH-JFAA}.
Applying~\eqref{eq:heat_euclidean_decay} at time $2t$, we obtain
\eqref{eq:heat-mixed-euclidean}.

\subsection{Dunkl translations and convolution}
\label{subsec:translations-convolution}

For $\mathbf{x}\in\mathbb R^N$ and
$f\in\mathcal S(\mathbb R^N)$, the Dunkl translation
$\tau_{\mathbf{x}}f$ is defined by
\begin{equation}\label{eq:translation}
    \tau_{\mathbf{x}}f(\mathbf{y})
    =
    c_k^{-1}\int_{\mathbb R^N}
    E(i\xi,\mathbf{x})
    E(i\xi,\mathbf{y})
    \mathcal F_kf(\xi)\,dw(\xi).
\end{equation}
Since $|E(i\xi,\mathbf{x})|\leq1$,
Plancherel's theorem gives an extension to $L^2(dw)$
satisfying
\[
    \|\tau_{\mathbf{x}}f\|_{L^2(dw)}
    \leq\|f\|_{L^2(dw)},
    \qquad \mathbf{x}\in\mathbb R^N.
\]

For $f,g\in\mathcal S(\mathbb R^N)$, the Dunkl convolution
is defined by
\begin{equation}\label{eq:conv_transform}
    f*g
    =
    c_k\mathcal F_k^{-1}
    \bigl[(\mathcal F_kf)(\mathcal F_kg)\bigr].
\end{equation}
Equivalently,
\begin{equation}\label{eq:conv_translation}
    (f*g)(\mathbf{x})
    =
    \int_{\mathbb R^N}
    f(\mathbf{y})\tau_{\mathbf{x}}g(-\mathbf{y})
    \,dw(\mathbf{y})
    =
    (g*f)(\mathbf{x}).
\end{equation}
In particular,
\begin{equation}\label{eq:conv_multiplier}
    \mathcal F_k(f*g)
    =
    c_k(\mathcal F_kf)(\mathcal F_kg).
\end{equation}
For these definitions and their properties, we refer
to~\cite{R1998,ThangaveluXu}.

We will use Young's inequality for convolution with
a radial function; see~\cite{ThangaveluXu}.
If $g\in L^1(dw)$ is radial, then convolution with $g$
is bounded on $L^p(dw)$, $1\leq p\leq\infty$, and
\begin{equation}\label{eq:conv_LpL1}
    \|f*g\|_{L^p(dw)}
    \leq
    \|f\|_{L^p(dw)}\|g\|_{L^1(dw)}.
\end{equation}
For $1\leq p<\infty$, the estimate~\eqref{eq:conv_LpL1}
and the density of $\mathcal S(\mathbb R^N)$ in $L^p(dw)$
allow us to extend $f\mapsto f*g$ uniquely to a bounded
operator on $L^p(dw)$.
For $f\in L^\infty(dw)$, we define
\[
    (f*g)(\mathbf{x})
    =
    \int_{\mathbb R^N}
    f(\mathbf{y})\tau_{\mathbf{x}}g(-\mathbf{y})
    \,dw(\mathbf{y}),
\]
where the integral is absolutely convergent since
$\|\tau_{\mathbf{x}}g\|_{L^1(dw)}
\leq\|g\|_{L^1(dw)}$ for radial $g$.

For $\phi\in\mathcal S(\mathbb R^N)$ and $t>0$, set
\[
    \phi_t(\mathbf{x})
    =
    t^{-\mathbf N}\phi(\mathbf{x}/t).
\]
The homogeneity of $dw$ gives
\begin{equation}\label{eq:convolution-dilation}
    \|\phi_t\|_{L^1(dw)}=\|\phi\|_{L^1(dw)},
    \qquad
    \mathcal F_k\phi_t(\xi)
    =
    (\mathcal F_k\phi)(t\xi).
\end{equation}
Consequently, if $\phi$ is radial, then
\begin{equation}\label{eq:radial-convolution-uniform}
    \|\phi_t*f\|_{L^p(dw)}
    \leq
    \|\phi\|_{L^1(dw)}\|f\|_{L^p(dw)},
    \qquad t>0,\quad 1\leq p\leq\infty,
\end{equation}
and, for $f\in L^2(dw)$,
\begin{equation}\label{eq:radial-convolution-transform}
    \mathcal F_k(\phi_t*f)(\xi)
    =
    c_k(\mathcal F_k\phi)(t\xi)
    \mathcal F_kf(\xi).
\end{equation}
The Dunkl transform and its inverse preserve radial
Schwartz functions. Thus we may choose a radial
$\phi\in\mathcal S(\mathbb R^N)$ such that
$\mathcal F_k\phi\in C_c^\infty(\mathbb R^N)$ and
$c_k\mathcal F_k\phi=1$ in a neighbourhood of the origin.
Then, for every $1<p<\infty$ and $f\in L^p(dw)$,
\begin{equation}\label{eq:radial-convolution-limits}
    \lim_{t\to0^+}\|\phi_t*f-f\|_{L^p(dw)}=0,
    \qquad
    \lim_{t\to\infty}\|\phi_t*f\|_{L^p(dw)}=0.
\end{equation}
Indeed, by~\eqref{eq:radial-convolution-transform},
Plancherel's theorem, and dominated convergence,
both limits hold in $L^2(dw)$, since
\[
    c_k(\mathcal F_k\phi)(t\xi)
    \longrightarrow
    \begin{cases}
        1,&t\to0^+,\\
        0,&t\to\infty,
    \end{cases}
    \qquad \xi\neq\mathbf0.
\]
For $f\in\mathcal S(\mathbb R^N)$,
estimate~\eqref{eq:radial-convolution-uniform}
gives uniform bounds for $\phi_t*f-f$ and $\phi_t*f$
in both $L^1(dw)$ and $L^\infty$.
H\"older's inequality therefore yields both limits
in $L^p(dw)$, $1<p<\infty$.
Finally, the density of $\mathcal S(\mathbb R^N)$
in $L^p(dw)$ and the uniform bound
in~\eqref{eq:radial-convolution-uniform}
give~\eqref{eq:radial-convolution-limits}
for every $f\in L^p(dw)$.

\subsection{A Dunkl--Calder\'on--Zygmund criterion}

We recall the kernel conditions introduced in
\cite[Definition~1.1]{THHHL-CZ}.
Suppose that $K$ is defined on
$\{(\mathbf{x},\mathbf{y}):d(\mathbf{x},\mathbf{y})>0\}$.
For some $0<\varepsilon\leq1$, assume that
\begin{equation}\label{eq:dunkl-cz-size}
    |K(\mathbf{x},\mathbf{y})|
    \leq
    \frac{C}{w(B(\mathbf{x},d(\mathbf{x},\mathbf{y})))}
    \left(\frac{d(\mathbf{x},\mathbf{y})}
               {\|\mathbf{x}-\mathbf{y}\|}\right)^\varepsilon,
\end{equation}
\begin{equation}\label{eq:dunkl-cz-regular-x}
    |K(\mathbf{x}',\mathbf{y})-K(\mathbf{x},\mathbf{y})|
    \leq
    \frac{C}{w(B(\mathbf{x},d(\mathbf{x},\mathbf{y})))}
    \left(\frac{\|\mathbf{x}'-\mathbf{x}\|}
               {\|\mathbf{x}-\mathbf{y}\|}\right)^\varepsilon
\end{equation}
when $\|\mathbf{x}'-\mathbf{x}\|
\leq d(\mathbf{x},\mathbf{y})/2$, and
\begin{equation}\label{eq:dunkl-cz-regular-y}
    |K(\mathbf{x},\mathbf{y}')-K(\mathbf{x},\mathbf{y})|
    \leq
    \frac{C}{w(B(\mathbf{x},d(\mathbf{x},\mathbf{y})))}
    \left(\frac{\|\mathbf{y}'-\mathbf{y}\|}
               {\|\mathbf{x}-\mathbf{y}\|}\right)^\varepsilon
\end{equation}
when $\|\mathbf{y}'-\mathbf{y}\|
\leq d(\mathbf{x},\mathbf{y})/2$.
Values on $\{d(\mathbf{x},\mathbf{y})=0\}$ may be
assigned arbitrarily, since this set has zero $dw\ \times dw$ measure. The kernel representation below refers to
the Euclidean disjointness of the supports.

\begin{proposition}\label{prop:dunkl-cz-criterion}
Let $\mathcal T$ be bounded on $L^2(dw)$ and let $K$
satisfy~\eqref{eq:dunkl-cz-size}--\eqref{eq:dunkl-cz-regular-y}.
Assume that, for bounded compactly supported $f,g$
with disjoint supports,
\begin{equation}\label{eq:representation}
    \langle\mathcal T f,g\rangle_{L^2(dw)}
    =
    \int_{\mathbb R^N}\int_{\mathbb R^N}
       K(\mathbf{x},\mathbf{y})f(\mathbf{y})
       \overline{g(\mathbf{x})}\,dw(\mathbf{y})\,dw(\mathbf{x}),
       \end{equation}
with an absolutely convergent integral.
Then $\mathcal T$ extends boundedly to $L^p(dw)$
for every $1<p<\infty$ and is of weak type $(1,1)$.
\end{proposition}

The $L^p(dw)$ assertion is
\cite[Theorem~2.1]{THHHL-CZ}.
The weak type $(1,1)$ estimate is proved in its proof;
see also~\cite[Theorem~2.3 and the subsequent remark]{THL-Maximal}.
The $L^2(dw)$ boundedness is an assumption of this
criterion and does not follow from the kernel estimates
alone.

\section{Fractional powers, operator domains, and Sobolev spaces}
\label{subsec:domains-sobolev}

In this section, we collect the definitions and approximation
properties needed below. We first consider powers of the Dunkl
Laplacian on $L^2(dw)$ and then define their closed realizations
on $L^p(dw)$, $1<p<\infty$.

\subsection{Positive fractional powers}\label{subs:powers} For $f\in\mathcal S(\mathbb R^N)$ and $s>0$, the fractional power $(-\Delta_k)^{s/2}f$  is defined as 
\[(-\Delta_k)^{s/2} f(\mathbf x)=\mathcal F_k^{-1} \big(\|\xi\|^s \mathcal F_kf(\xi)\big)(\mathbf x)\]
and 
\[(-\Delta_k)^{s/2} f \in L^p(dw) \ \ \text{ for }f \in \mathcal{S}(\mathbb{R}^N),\ \ 1 \leq p \leq \infty.\]
Indeed, since\ $\|\xi\|^s\mathcal F_kf(\xi)\in L^1(dw)\cap L^2(dw)$, $(-\Delta_k)^{s/2} f$ is well defined and it is a bounded $L^2(dw)$ function. To see that $(-\Delta_k)^{s/2}f$ belongs to $L^p(dw)$, $1\leq p<\infty$, we fix a radial function $
\psi\in C_c^\infty(\mathbb R^N)$ such that $\psi(\xi)=0$ in a neighborhood of the origin  and $\sum_{n\in \mathbb Z}\psi(2^n\xi)=1$ for $\xi\ne 0$. Let $\Phi(\mathbf x)=\mathcal F_k^{-1} (\|\xi\|^s\psi(\xi))(\mathbf x)$. Then $\Phi$ is a radial Schwartz class function. Furthermore, 

\begin{align*}
    \mathcal F_k^{-1}\bigl(\|\cdot\|^s\mathcal F_k f\bigr)(\mathbf{x})
    &=
    \frac{1}{c_k}\int_{\mathbb R^N}
        \|\xi\|^s
        \left(\sum_{n=0}^{\infty}\psi(2^n\xi)\right)
        \mathcal F_k f(\xi)\,E(i\xi,\mathbf{x})\,dw(\xi)\\
    &\quad+
    \frac{1}{c_k}\int_{\mathbb R^N}
        \|\xi\|^s
        \left(1-\sum_{n=0}^{\infty}\psi(2^n\xi)\right)
        \mathcal F_k f(\xi)\,E(i\xi,\mathbf{x})\,dw(\xi).
\end{align*}
The second integral defines a Schwartz class function. To deal with the first one, we observe that 
\begin{equation*}
    \begin{split}
       c_k^{-1} \int_{\mathbb R^N}  \|\xi\|^s \psi(2^n\xi)\mathcal F_kf(\xi)E(i\xi,\mathbf x)\, dw(\xi) &= 2^{-ns}c_k^{-1}\int_{\mathbb R^N} \|2^n\xi\|^s\psi(2^n\xi)\mathcal F_kf(\xi)E(i\xi,\mathbf x)\, dw(\xi)\\&=2^{-ns}c_k^{-1}\Phi_{2^n}*f(\mathbf x).\\
    \end{split}
\end{equation*}
By~\eqref{eq:conv_LpL1}, we have
\[
    \|\Phi_{2^n}*f\|_{L^p(dw)}
    \leq \|\Phi_{2^n}\|_{L^1(dw)}\|f\|_{L^p(dw)}
    =\|\Phi\|_{L^1(dw)}\|f\|_{L^p(dw)}.
\]
Consequently, since $s>0$,
\[
    \sum_{n=0}^{\infty}
    \bigl\|2^{-ns}c_k^{-1}\Phi_{2^n}*f\bigr\|_{L^p(dw)}
    \leq
    c_k^{-1}\|\Phi\|_{L^1(dw)}\|f\|_{L^p(dw)}
    \sum_{n=0}^{\infty}2^{-ns}
    <\infty.
\]
Thus, the function defined by the first integral belongs
to $L^p(dw)$, which completes the proof.

\subsection{The space $\mathcal D$} Let 
\begin{equation}\label{eq:Riesz-core}
    \mathcal D
    =
    \mathcal F_k^{-1}
    \bigl(C_c^\infty(\mathbb R^N\setminus\{0\})\bigr).
\end{equation}

Since the Dunkl transform is an automorphism of
$\mathcal S(\mathbb R^N)$, we have
$\mathcal D\subseteq\mathcal S(\mathbb R^N)$.
We will use the following density property.

\begin{lemma}\label{lem:riesz-core-lp-density}
The space $\mathcal D$ is dense in $L^p(dw)$
for every $1<p<\infty$.
\end{lemma}

\begin{proof}
We fix a radial function $\phi\in\mathcal S(\mathbb R^N)$
such that $\mathcal F_k\phi\in C_c^\infty(\mathbb R^N)$
and $c_k\mathcal F_k\phi=1$ in a neighbourhood
of the origin.

For $f\in\mathcal S(\mathbb R^N)$ and
$0<\varepsilon<1$, formula~\eqref{eq:radial-convolution-transform}
gives
\[
    \mathcal F_k(\phi_\varepsilon*f-\phi_{\varepsilon^{-1}}*f)
    =
    c_k\bigl(
        (\mathcal F_k\phi)(\varepsilon\cdot)
        -(\mathcal F_k\phi)(\varepsilon^{-1}\cdot)
    \bigr)\mathcal F_kf
    \in C_c^\infty(\mathbb R^N\setminus\{0\}).
\]
Thus $\phi_\varepsilon*f-\phi_{\varepsilon^{-1}}*f
\in\mathcal D$. By~\eqref{eq:radial-convolution-limits},
\[
    \|f-(\phi_\varepsilon*f-\phi_{\varepsilon^{-1}}*f)
    \|_{L^p(dw)}
    \leq
    \|f-\phi_\varepsilon*f\|_{L^p(dw)}
    +\|\phi_{\varepsilon^{-1}}*f\|_{L^p(dw)}
    \longrightarrow0.
\]
The density of $\mathcal S(\mathbb R^N)$ in $L^p(dw)$
finishes the proof.
\end{proof}

\subsection{Fractional powers of the Dunkl-Laplace operator on $L^2(dw)$}
\label{subsec:fractional-powers-l2}

For $s>0$, by the Plancherel equation \eqref{eq:Plancherel}, we extend the action of $(-\Delta_k)^{s/2}$ in the space $L^2(dw)$ setting 
\begin{equation}\label{eq:fractional-positive}
    (-\Delta_k)^{s/2}f
    =
    \mathcal F_k^{-1}
    \bigl(\|\cdot\|^s\mathcal F_kf\bigr) \quad \text{for } f\in   \operatorname{Dom}_2((-\Delta_k)^{s/2}),
\end{equation}
where 
\begin{equation}\label{eq:fractional-positive-domain}
    \operatorname{Dom}_2((-\Delta_k)^{s/2})
    =
    \left\{
        f\in L^2(dw):
        \int_{\mathbb R^N}
        \|\xi\|^{2s}
        |\mathcal F_kf(\xi)|^2
        \,dw(\xi)<\infty
    \right\}.
\end{equation} 
Similarly, we set
\[
    (-\Delta_k)^{-s/2}f
    =\mathcal F_k^{-1}\bigl(\|\cdot\|^{-s}\mathcal F_kf\bigr),
    \qquad
    \operatorname{Dom}_2((-\Delta_k)^{-s/2})
    =
    \bigl\{f\in L^2(dw):
        \|\cdot\|^{-s}\mathcal F_kf\in L^2(dw)\bigr\}.
\]

The operators  $(-\Delta_k)^{s/2}$ and $(-\Delta_k)^{-s/2}$
map $\mathcal D$ onto itself, and
\begin{equation}\label{eq:fractional-inverse-core}
    (-\Delta_k)^{s/2}(-\Delta_k)^{-s/2}f
    =
    (-\Delta_k)^{-s/2}(-\Delta_k)^{s/2}f
    =f,
    \qquad f\in\mathcal D.
\end{equation}

These are nonnegative self-adjoint operators on $L^2(dw)$.
The domain of $(-\Delta_k)^{s/2}$ contains
$\mathcal S(\mathbb R^N)$, whereas the domain of
$(-\Delta_k)^{-s/2}$ need not.

For $s\geq0$, we set
\begin{equation}\label{eq:dunkl-sobolev-space}
    H^{s,2}_{\Delta_k}
    =
    \operatorname{Dom}_2((I-\Delta_k)^{s/2}),
    \qquad
    \|f\|_{H^{s,2}_{\Delta_k}}
    =
    \|(I-\Delta_k)^{s/2}f\|_{L^2(dw)}.
\end{equation}
By Plancherel's theorem,
\[
    \|f\|_{H^{s,2}_{\Delta_k}}^2
    =
    \int_{\mathbb R^N}
    (1+\|\xi\|^2)^s
    |\mathcal F_kf(\xi)|^2
    \,dw(\xi).
\]
Consequently, for $s>0$,
\begin{equation}\label{eq:sobolev-graph-equivalence}
\begin{split}
    H^{s,2}_{\Delta_k}&=\operatorname{Dom}_2((-\Delta_k)^{s/2}),\\
    \|f\|_{H^{s,2}_{\Delta_k}}
    &\asymp
    \|f\|_{L^2(dw)}
    +
    \|(-\Delta_k)^{s/2}f\|_{L^2(dw)}.
\end{split}
\end{equation}

\begin{lemma}\label{lem:spectral-core-sobolev}
Let $s>0$. For every $f\in H^{s,2}_{\Delta_k}$, there are
$f_j\in\mathcal D$ such that
\begin{equation}\label{eq:spectral-core-approximation}
    \|f_j-f\|_{L^2(dw)}
    +
    \|(-\Delta_k)^{s/2}(f_j-f)\|_{L^2(dw)}
    \longrightarrow0.
\end{equation}
In particular, $\mathcal D$ and $\mathcal S(\mathbb R^N)$
are cores for both self-adjoint operators: $((-\Delta_k)^{s/2}, \operatorname{Dom}_2((-\Delta_k)^{s/2}))$ and
$((I-\Delta_k)^{s/2}, \operatorname{Dom}_2((I-\Delta_k)^{s/2}))$.
\end{lemma}

\begin{proof}
The measure
$(1+\|\xi\|^{2s})\,dw(\xi)$
is locally finite, absolutely continuous with respect
to the Lebesgue measure. Hence
$C_c^\infty(\mathbb R^N\setminus\{0\})$ is dense
in the corresponding $L^2$ space.
Choose $g_j$ in this class such that
\[
    \int_{\mathbb R^N}
    (1+\|\xi\|^{2s})
    |g_j(\xi)-\mathcal F_kf(\xi)|^2
    \,dw(\xi)
    \longrightarrow0.
\]
For $f_j=\mathcal F_k^{-1}g_j\in\mathcal D$,
Plancherel's theorem~\eqref{eq:Plancherel} gives
\begin{align*}
    &\|f_j-f\|_{L^2(dw)}^2
    +
    \|(-\Delta_k)^{s/2}(f_j-f)\|_{L^2(dw)}^2=
    \int_{\mathbb R^N}
    (1+\|\xi\|^{2s})
    |g_j(\xi)-\mathcal F_kf(\xi)|^2
    \,dw(\xi)
    \longrightarrow0.
\end{align*}
The remaining assertion follows
from~\eqref{eq:sobolev-graph-equivalence}.
\end{proof}

 \begin{lemma}
     For $s>0$, the space $\mathcal D$ is a core for the self-adjoint operator 
     \[((-\Delta_k)^{-s/2}, \operatorname{Dom}_2((-\Delta_k)^{-s/2})).\]
 \end{lemma}
 \begin{proof}
     Suppose $f\in  \operatorname{Dom}_2((-\Delta_k)^{-s/2}))$. Fix $0<\varepsilon<1$. Then there is $0<\delta<1$ such that 
     \[\int_{\|\xi\|\leq \delta}|\mathcal F_k f(\xi)|^2 (1+\|\xi\|^{-2s})\, dw(\xi)\leq \varepsilon^2.\]
 Now, choose  $g\in C_c^\infty(\mathbb R^N\setminus B(0,\delta/2))$ such that $\|(\mathcal F_kf)\chi_{B(0,\delta)^c}-g\|_{L^2(dw)}\leq \varepsilon (1+2^{2s}\delta^{-2s})^{-1}$. In particular $\|g\chi_{B(0,\delta)}\|_{L^2(dw)}\leq \varepsilon (1+2^{2s}\delta^{-2s})^{-1}$. So, 
 \begin{equation*}
     \begin{split}
         &\int_{\mathbb R^N} |\mathcal F_kf(\xi)-g(\xi)|^2 (1+\|\xi\|^{-2s})\, dw(\xi) \\
         &\leq    \int_{\|\xi\|\geq \delta } |\mathcal F_kf(\xi)-g(\xi)|^2 (1+\|\xi\|^{-2s})\, dw(\xi) +  \int_{\|\xi\|< \delta } |\mathcal F_kf(\xi)-g(\xi)|^2 (1+\|\xi\|^{-2s})\, dw(\xi)\\
        & \leq  \int_{\|\xi\|\geq \delta } |\mathcal F_kf(\xi)-g(\xi)|^2 (1+\delta^{-2s})\, dw(\xi)\\
        & \ \ \ + 2 \int_{\|\xi\|< \delta } |\mathcal F_kf(\xi)|^2 (1+\|\xi\|^{-2s})\, dw(\xi)
   + 2  \int_{\delta/2<\|\xi\|< \delta } |g(\xi)|^2 (1+\|\xi\|^{-2s})\, dw(\xi) \leq 5\varepsilon^2.\end{split}
 \end{equation*}\end{proof}

\subsection{Heat semigroup representations}
\label{subsec:heat-representations}

We now give an integral representation of negative
fractional powers of the Dunkl Laplacian in terms
of the heat semigroup.

\begin{lemma}\label{lem:fractional-heat-representation}
Let $s>0$ and
$f\in\operatorname{Dom}_2((-\Delta_k)^{-s/2})$. Then
\begin{equation}\label{eq:fractional-negative-heat}
    (-\Delta_k)^{-s/2}f
    =
    \lim_{\substack{\varepsilon\to0^+\\M\to\infty}}
    \frac{1}{\Gamma(s/2)}
    \int_\varepsilon^M t^{s/2-1}H_tf\,dt
    \quad\text{in }L^2(dw).
\end{equation}
For $f\in\mathcal D$, the integral over $(0,\infty)$
converges absolutely in $L^2(dw)$.
\end{lemma}

\begin{proof}
For $\xi\neq 0$,
\[
    0\leq
    \frac{1}{\Gamma(s/2)}
    \int_\varepsilon^M t^{s/2-1}
        e^{-t\|\xi\|^2}\,dt
    \leq
    \frac{1}{\Gamma(s/2)}
    \int_0^\infty t^{s/2-1}
        e^{-t\|\xi\|^2}\,dt
    =
    \|\xi\|^{-s}.
\]
Applying the Dunkl transform to the truncated integral,
we obtain~\eqref{eq:fractional-negative-heat}
by Plancherel's theorem and dominated convergence.

If $f\in\mathcal D$, choose $a>0$ such that
$\|\xi\|\geq a$ on
$\operatorname{supp}\mathcal F_kf$. Then
\[
    \int_0^\infty t^{s/2-1}\|H_tf\|_{L^2(dw)}\,dt
    \leq
    \|f\|_{L^2(dw)}
    \int_0^\infty t^{s/2-1}e^{-a^2t}\,dt
    =
    \Gamma(s/2)a^{-s}\|f\|_{L^2(dw)}.
\]

Thus, the integral in~\eqref{eq:fractional-negative-heat}
converges absolutely in $L^2(dw)$ for $f\in\mathcal D$,
which finishes the proof.

\end{proof}

\subsection{Closability and domains on $L^p(dw)$}
\label{subsec:operator-domains-lp}
{
\begin{lemma}\label{Delta_p_closed}
    Suppose $1<p<\infty$ and $s>0$. Then the operator $(-\Delta_k)^{s/2}$, initially defined on $\mathcal S(\mathbb R^N)$, is closable in $L^p(dw)$. Moreover, the closures in $L^p(dw)$ of $(-\Delta_k)^{s/2}$ on $\mathcal S(\mathbb R^N)$ and on $\mathcal D$ coincide. 
\end{lemma}
\begin{proof}
Suppose  that
\[
  {f_j\in\mathcal S(\mathbb R^N),} \quad   f_j\longrightarrow0,
    \qquad
    (-\Delta_k)^{s/2}f_j\longrightarrow g
    \quad\text{in }L^p(dw).
\]
Let $p'=p/(p-1)$. Then 
$(-\Delta_k)^{s/2}\varphi\in L^{p'}(dw) \cap L^2(dw)$ for
$\varphi\in\mathcal S(\mathbb R^N)$ (see Subsection \ref{subs:powers}).
Self-adjointness in $L^2(dw)$ therefore gives
\begin{align*}
    \int_{\mathbb R^N}g\overline{\varphi}\,dw
    &=
    \lim_{j\to\infty}
    \int_{\mathbb R^N}
        (-\Delta_k)^{s/2}f_j\,\overline{\varphi}\,dw=
    \lim_{j\to\infty}
    \int_{\mathbb R^N}
        f_j\,\overline{(-\Delta_k)^{s/2}\varphi}\,dw
    =0.
\end{align*}
The density of $\mathcal S(\mathbb R^N)$ in $L^{p'}(dw)$
implies $g=0$. Hence, $(-\Delta_k)^{s/2}$ is closable on $\mathcal S(\mathbb R^N)$ in  $L^p(dw)$.  

Now, suppose $f\in\mathcal S(\mathbb R^N)$. Let $\phi$ be as in the proof of Lemma \ref{lem:riesz-core-lp-density}. Then $f^{\{\varepsilon\}}=f*\phi_{\varepsilon}-f*\phi_{\varepsilon^{-1}}\in \mathcal D$, and 
\[(-\Delta_k)^{s/2} f^{\{\varepsilon\}}=((-\Delta_k)^{s/2} f)*\phi_{\varepsilon} -((-\Delta_k)^{s/2} f)*\phi_{\varepsilon^{-1}}\]
By virtue of \eqref{eq:radial-convolution-limits}, the first term on the right-hand side tends to $(-\Delta_k)^{s/2}f$ in $L^p(dw)$, while the second one tends to 0, as $\varepsilon \to 0$. So the two closures coincide. 
\end{proof}

}
Let
\begin{equation}\label{eq:H}
    \mathcal H
    =
    \bigcup_{{\alpha\in R\ , \ k(\alpha)>0}}
    \alpha^\perp,
\end{equation}
with $\mathcal H=\varnothing$ if there are no roots
of positive multiplicity.
\begin{lemma}\label{lem:closability-lp}
Let $1<p<\infty$ and $\beta\in\mathbb N_0^N$.
The operator $\partial^\beta$,
initially defined on $\mathcal S(\mathbb R^N)$,
is closable in $L^p(dw)$.
The closures of $\partial^\beta$, initially defined on
$C_c^\infty(\mathbb R^N)$ and on $\mathcal S(\mathbb R^N)$, coincide.
\end{lemma}

\begin{proof}
Suppose that $f_j\in\mathcal S(\mathbb R^N)$ and
\[
    f_j\longrightarrow0,
    \qquad
    \partial^\beta f_j\longrightarrow g
    \quad\text{in }L^p(dw).
\]
On every compact subset of
$\mathbb R^N\setminus\mathcal H$, the density of $dw$
is bounded above and below by positive constants.
Thus, for
$\varphi\in C_c^\infty(\mathbb R^N\setminus\mathcal H)$,
\begin{align*}
    \int_{\mathbb R^N}g(\mathbf{x})\varphi(\mathbf{x})
        \,d\mathbf{x}
    &=
    \lim_{j\to\infty}
    \int_{\mathbb R^N}
        \partial^\beta f_j(\mathbf{x})\varphi(\mathbf{x})
        \,d\mathbf{x}=
    (-1)^{|\beta|}
    \lim_{j\to\infty}
    \int_{\mathbb R^N}
        f_j(\mathbf{x})\partial^\beta\varphi(\mathbf{x})
        \,d\mathbf{x}
    =0.
\end{align*}
Hence $g=0$ almost everywhere on
$\mathbb R^N\setminus\mathcal H$. Since $w(\mathcal H)=0$,
we obtain $g=0$ in $L^p(dw)$, which proves that $\partial^{\beta}$, initially defined on $\mathcal{S}(\mathbb{R}^N)$, is closable in $L^p(dw)$.

Finally, choose $\zeta\in C_c^\infty(\mathbb R^N)$
such that $0\leq\zeta\leq1$ and $\zeta=1$ on
$B(0,1)$. For $f\in\mathcal S(\mathbb R^N)$,
\begin{align*}
    \partial^\beta\bigl(\zeta(\cdot/j)f\bigr)
        -\partial^\beta f
    &=
    \bigl(\zeta(\cdot/j)-1\bigr)\partial^\beta f+
    \sum_{0<\gamma\leq\beta}
        \binom{\beta}{\gamma}
        j^{-|\gamma|}
        (\partial^\gamma\zeta)(\cdot/j)
        \partial^{\beta-\gamma}f.
\end{align*}
Dominated convergence and the boundedness of the derivatives
of $\zeta$ give
\[
    \|\zeta(\cdot/j)f-f\|_{L^p(dw)}
    +
    \|\partial^\beta(\zeta(\cdot/j)f)-\partial^\beta f\|_{L^p(dw)}
    \longrightarrow0.
\]
This proves equality of the two closures.
\end{proof}

We denote the closures of $(-\Delta_k)^{s/2}$ and
$\partial^\beta$ in $L^p(dw)$ by the same symbols and
their domains by $\operatorname{Dom}_p((-\Delta_k)^{s/2})$
and $\operatorname{Dom}_p(\partial^\beta)$, respectively.
In particular,
$f\in\operatorname{Dom}_p((-\Delta_k)^{s/2})$
if and only if there are $f_j\in\mathcal S(\mathbb R^N)$
and $g\in L^p(dw)$ such that
\begin{equation}\label{eq:fractional-domain-approximation}
    f_j\longrightarrow f,
    \qquad
    (-\Delta_k)^{s/2}f_j\longrightarrow g
    \quad\text{in }L^p(dw).
\end{equation}
By Lemma~\ref{Delta_p_closed}, the approximating functions
$f_j$ may equivalently be required to belong to $\mathcal D$.
We then set $(-\Delta_k)^{s/2}f=g$.
Lemma~\ref{Delta_p_closed} ensures that $g$
is uniquely determined by $f$.
The domain is a Banach space with the graph norm
\[
    \|f\|_{L^p(dw)}
    +
    \|(-\Delta_k)^{s/2}f\|_{L^p(dw)}.
\]
For $p=2$, this definition agrees
with~\eqref{eq:fractional-positive-domain},
by Lemma~\ref{lem:spectral-core-sobolev}.

\subsection{Sobolev spaces on $L^p(dw)$}
\label{subsec:weighted-sobolev}

Let $1<p<\infty$ and let $s>0$.
For $u\in\mathcal S(\mathbb R^N)$, we set
\[
    (I-\Delta_k)^{s/2}u
    =
    \mathcal F_k^{-1}
    \bigl((1+\|\xi\|^2)^{s/2}\mathcal F_ku(\xi)\bigr).
\]
We denote by $H_{\Delta_k}^{s,p}$ the completion of
$\mathcal S(\mathbb R^N)$ with respect to the norm
\begin{equation}\label{eq:dunkl-sobolev-space-lp}
    \|u\|_{H_{\Delta_k}^{s,p}}
    =
    \|(I-\Delta_k)^{s/2}u\|_{L^p(dw)}.
\end{equation}
For $p=2$, this gives the space $H^{s,2}_{\Delta_k}$ defined
in~\eqref{eq:dunkl-sobolev-space}, with the same norm,
by Lemma~\ref{lem:spectral-core-sobolev}.

 We observe that for $1<p<\infty$ and for $s>0$, there is a constant $C_{p,s}>1$ such that for all $u\in\mathcal S(\mathbb R^N)$, we have 
\begin{equation}\label{comparison} C_{p,s}^{-1} \|(I-\Delta_k)^{s/2} u\|_{L^p(dw)}\leq \|u\|_{L^p(dw)}+\|(-\Delta_k)^{s/2}u\|_{L^p(dw)}\leq C_{p,s} \|(I-\Delta_k)^{s/2} u\|_{L^p(dw)}. \end{equation}
To see this, we recall that the operators $(I-\Delta_k)^{s/2}$ and $(I-\Delta_k)^{-s/2}$ map bijectively $\mathcal S(\mathbb R^N)$ onto $\mathcal S(\mathbb R^N)$. 
Let $\eta\in C_c^\infty(\mathbb R^N)$ be a radial function equal to one in a neighborhood of the origin. Then 
\begin{equation*}\begin{split}
    \mathcal F_k((I-\Delta_k)^{s/2} u)(\xi)&=(1+\|\xi\|^2)^{s/2}\eta(\xi)\mathcal F_ku(\xi)+\frac{(1+\|\xi\|^2)^{s/2}(1-\eta(\xi))}{\|\xi\|^{s}}(\|\xi\|^s\mathcal F_ku(\xi))\\
    &=:a_1(\xi)\mathcal F_ku(\xi)+a_2(\xi) (\|\xi\|^s\mathcal F_ku(\xi)).
\end{split} \end{equation*}
The symbols $a_1(\xi)$ and $a_2(\xi)$ satisfy \eqref{eq:multiplier-annulus}, so the corresponding multiplier operators are bounded on $L^p(dw)$, which proves the first inequality.  The second inequality follows from the 
\[\|(I-\Delta_k)^{-s/2} f\|_{L^p(dw)}+ \|(-\Delta_k)^{s/2}(I-\Delta_k)^{-s/2} f\|_{L^p(dw)}\leq C_{p,s} \|f\|_{L^p(dw)},\]
which is again a consequence of the H\"ormander multiplier theorem for the Dunkl transform \cite{DH-JFA}. 

The space $H_{\Delta_k}^{s,p}$ embeds continuously and
injectively into $L^p(dw)$. The continuity follows from \eqref{comparison}.
To prove injectivity, let $u_j\in\mathcal S(\mathbb R^N)$
and suppose that
\[
    u_j\longrightarrow0,
    \qquad
    (I-\Delta_k)^{s/2}u_j\longrightarrow g
    \quad\text{in }L^p(dw).
\]
For every $\varphi\in\mathcal S(\mathbb R^N)$, Plancherel's
theorem~\eqref{eq:Plancherel} gives
\begin{align*}
    \int_{\mathbb R^N}g\,\overline{\varphi}\,dw
    &=
    \lim_{j\to\infty}
    \int_{\mathbb R^N}
        (I-\Delta_k)^{s/2}u_j\,\overline{\varphi}\,dw=
    \lim_{j\to\infty}
    \int_{\mathbb R^N}
        u_j\,\overline{(I-\Delta_k)^{s/2}\varphi}\,dw
    =0,
\end{align*}
since $(I-\Delta_k)^{s/2}\varphi\in\mathcal S(\mathbb R^N)$.
By density of $\mathcal S(\mathbb R^N)$ in $L^{p'}(dw)$,
we obtain $g=0$. Thus $\|u_j\|_{H_{\Delta_k}^{s,p}}\to0$,
which proves injectivity.

{Finally, it follows from \eqref{comparison} that the  space $H^{s,p}_{\Delta_k}$, $s>0$, $1<p<\infty$,  is characterized by the Bessel potential $(I-\Delta_k)^{-s/2}$, namely $f\in H^{s,p}_{\Delta_k}$ if and only if there is $g\in L^p(dw)$ such that 
$$ f=(I-\Delta_k)^{-s/2}g=\Gamma(s/2)^{-1}\int_0^\infty e^{-t}t^{s/2}H_tg\frac{dt}{t}.$$
}
For a positive integer $m$, we denote by $W_{k,\partial}^{m,p}$ the completion of
$C_c^\infty(\mathbb R^N)$ with respect to the norm
\begin{equation}\label{eq:weighted-sobolev-norm}
    \|u\|_{W_{k,\partial}^{m,p}}
    =
    \big(
        \sum_{|\beta|\leq m}
        \|\partial^\beta u\|_{L^p(dw)}^p
    \big)^{1/p}.
\end{equation}

\begin{lemma}\label{lem:sobolev-closure}
The space $W_{k,\partial}^{m,p}$ embeds continuously and
injectively into $L^p(dw)$. Replacing $C_c^\infty(\mathbb R^N)$
by $\mathcal S(\mathbb R^N)$ in its definition gives the same
space with the same norm.

For every $f\in W_{k,\partial}^{m,p}$, we have
$f\in\operatorname{Dom}_p(\partial^\beta)$ for $|\beta|\leq m$,
and there is a sequence $(f_j)$ in $C_c^\infty(\mathbb R^N)$
such that
\begin{equation}\label{eq:weighted-sobolev-approximation}
    \|\partial^\beta f_j-\partial^\beta f\|_{L^p(dw)}
    \longrightarrow0,
    \qquad |\beta|\leq m.
\end{equation}
In particular,~\eqref{eq:weighted-sobolev-norm} holds for $f$.
\end{lemma}

\begin{proof} For the proof, we use the same arguments as those  in the proof of Lemma \ref{lem:closability-lp}, applied to all
$|\beta|\leq m$. We omit the details. 
\end{proof}

\section{ Higher-order Riesz transforms based on mixed-type derivatives}
\label{sec:riesz-problem}
\subsection{Statements of results}
For the Dunkl derivatives, the $L^2(dw)$ boundedness of
higher-order Riesz transforms follows directly from
Plancherel's theorem. Indeed, for
$\beta\in\mathbb N_0^N$, $|\beta|\geq1$, and $f\in\mathcal D$,
\[
 \mathcal F_k
 \bigl(T^\beta(-\Delta_k)^{-|\beta|/2}f\bigr)(\xi)
 =
 \frac{i^{|\beta|}\xi^\beta}{\|\xi\|^{|\beta|}}
 \mathcal F_kf(\xi).
\]
Since $|\xi^\beta|\leq\|\xi\|^{|\beta|}$, we obtain
\begin{equation}\label{eq:dunkl-riesz-bound}
 \|T^\beta(-\Delta_k)^{-|\beta|/2}f\|_{L^2(dw)}
 \leq\|f\|_{L^2(dw)}.
\end{equation}
These multipliers are smooth away from the origin
and homogeneous of degree zero.
Hence these symbols satisfy~\eqref{eq:multiplier-annulus}.
The corresponding operators are therefore bounded on $L^p(dw)$
for $1<p<\infty$ and are of weak type $(1,1)$. Our aim is to obtain the same estimates in the case where the Dunkl operators $T^\beta$ are replaced by the ordinary partial derivatives $\partial^\beta$. 

For $\beta\in\mathbb N_0^N$,
$|\beta|\geq1$, we consider 
\begin{equation}\label{eq:ordinary-riesz-definition} 
 \partial^\beta(-\Delta_k)^{-|\beta|/2}f,
 \qquad f\in\mathcal D,
\end{equation}
where $\mathcal D$ is given by \eqref{eq:Riesz-core}.
The operator is well defined, since
$(-\Delta_k)^{-|\beta|/2}$ maps $\mathcal D$ bijectively onto $\mathcal D\subset \mathcal S(\mathbb R^N)$. 
We shall prove the following results.

\begin{theorem}\label{teo:main_main}
    Suppose $1<p<\infty$, $\beta\in \mathbb N_0^N$, $|\beta|\geq 1.$ Then there is a constant $C_{\beta,p}$ such that 
    \begin{equation}\label{eq:ordinary-riesz-bound_p}
 \|\partial^\beta(-\Delta_k)^{-|\beta|/2}f\|_{L^p(dw)}
 \leq C_{\beta,p}\|f\|_{L^p(dw)},
 \qquad f\in\mathcal D.
\end{equation}
By Lemma~\ref{lem:riesz-core-lp-density}, the operator $\partial^\beta (-\Delta_k)^{-|\beta|/2}$
has a unique bounded extension to $L^p(dw)$,
which we denote by $\mathcal R_{\beta,p}$. 

Let $\mathcal R_{\beta}=\mathcal R_{\beta,2}$ denote the extension of $\partial^\beta (-\Delta_k)^{-|\beta|/2}$ in $L^2(dw)$. These extensions agree on intersections of their domains.
In particular,
$\mathcal R_{\beta,p}f=\mathcal R_{\beta,2}f$
for $f\in L^p(dw)\cap L^2(dw)$.
    There is a constant $C_{\beta}>0$ such that 
    \begin{equation}\label{eq:weak(1.1)}
        w(\{\mathbf x\in\mathbb R^N: |\mathcal R_\beta f(\mathbf x)|>\lambda\})\leq C_\beta \frac{\|f\|_{L^1(dw)}}{\lambda}\qquad \lambda>0,\quad f\in L^1(dw)\cap L^2(dw).
    \end{equation}
\end{theorem}

\begin{corollary}\label{cor:ordinary-derivatives-lp}
Let $1<p<\infty$ and $\beta\in\mathbb N_0^N$,
$|\beta|\geq1$. Then there is a constant $C_{\beta,p}>0$
such that
\begin{equation}\label{eq:ordinary-derivatives-lp}
    \|\partial^\beta f\|_{L^p(dw)}
    \leq C_{\beta,p}
       \|(-\Delta_k)^{|\beta|/2}f\|_{L^p(dw)},
    \qquad f\in\mathcal S(\mathbb R^N).
\end{equation}
Moreover,
\[
    \operatorname{Dom}_p((-\Delta_k)^{|\beta|/2})
    \subseteq \operatorname{Dom}_p(\partial^\beta),
\]
and~\eqref{eq:ordinary-derivatives-lp} holds for every
$f\in\operatorname{Dom}_p((-\Delta_k)^{|\beta|/2})$.
Here the operators are understood as the closures
introduced in Subsection~\ref{subsec:operator-domains-lp}.

Furthermore, the closures in $L^p(dw)$ of $\partial^\beta$,
initially defined on $\mathcal S(\mathbb R^N)$
and on $\mathcal D$, coincide.
\end{corollary}

Note that \eqref{eq:ordinary-riesz-bound_p} and
\eqref{eq:ordinary-derivatives-lp}, restricted to
$\mathcal D$, are equivalent, since
$(-\Delta_k)^{|\beta|/2}$ maps $\mathcal D$ bijectively
onto itself. The passage from $\mathcal D$ to
$\mathcal S(\mathbb R^N)$ in
\eqref{eq:ordinary-derivatives-lp} is a consequence of Lemma \ref{Delta_p_closed} and the  closability of $\partial^\beta$ in $L^p(dw)$ on the Schwartz class (see Lemma \ref{lem:closability-lp}). 

The reverse estimate fails in general. Indeed,
in Section~\ref{sec:failure}, for every integer $m\geq1$,
every $1<p<\infty$, and every nonempty root system,
we choose a nonnegative multiplicity function and
construct $f_n\in C_c^\infty(\mathbb R^N)$ such that
\[
    \sum_{|\beta|\leq m}
    \|\partial^\beta f_n\|_{L^p(dw)}
    \longrightarrow0,
    \qquad
    \|(-\Delta_k)^{m/2}f_n\|_{L^p(dw)}
    \longrightarrow\infty.
\]
Thus the norm of $(-\Delta_k)^{m/2}f$ cannot,
in general, be controlled by the $L^p(dw)$ norms
of the ordinary derivatives of $f$ up to order $m$.

 \subsection{Strategy of proofs} The multiplier argument leading to
\eqref{eq:dunkl-riesz-bound} does not apply directly to
$\partial^\beta (-\Delta_k)^{-|\beta|/2}$, since ordinary derivatives are not
represented by Dunkl multipliers  under
$\mathcal F_k$. We shall use the heat semigroup
representation of $(-\Delta_k)^{-|\beta|/2}$ and
estimates for ordinary derivatives of its kernel. 
By Lemma~\ref{lem:fractional-heat-representation},
for $f\in\mathcal D$, we have
\begin{equation}\label{eq:negative-power-heat}
 (-\Delta_k)^{-|\beta|/2}f
 =
 \frac1{\Gamma(|\beta|/2)}
 \int_0^\infty t^{|\beta|/2-1}H_tf\,dt,
\end{equation}
where the integral converges absolutely in $L^2(dw)$.
This leads to the operators
\begin{equation}\label{eq:riesz-dyadic-pieces}
 S_jf
 =
 \frac1{\Gamma(|\beta|/2)}
 \int_{2^j}^{2^{j+1}}
 t^{|\beta|/2-1}\partial^\beta H_tf\,dt,
 \qquad j\in\mathbb Z,\quad f\in\mathcal D.
\end{equation}
We shall prove uniform $L^2(dw)$ bounds for finite sums
of the operators $S_j$ by the Cotlar--Knapp--Stein lemma.
The $L^p(dw)$ bounds for $p\neq2$ and the weak type
$(1,1)$ estimate will follow from Calder\'on--Zygmund
theory adapted to the Dunkl setting.

\section{Proof of Theorem~\ref{teo:main_main} -\texorpdfstring{$L^2(dw)$}{L2}-case}\label{sec:proof_L2}

\subsection{Auxiliary estimates}
We first establish estimates for ordinary derivatives of the heat
kernel and a comparison of the heat kernels at different times.

\begin{lemma}\label{lem:derivative}
Let $\gamma\in\mathbb N_0^N$. There is a constant $C_\gamma>0$
such that for all $\mathbf{x},\mathbf{y}\in\mathbb R^N$ and $t>0$
we have
\begin{equation}\label{eq:derivative}
    |\partial_{\mathbf{x}}^\gamma h_t(\mathbf{x},\mathbf{y})|
    \leq C_\gamma t^{-|\gamma|/2}h_{2t}(\mathbf{x},\mathbf{y}).
\end{equation}
Consequently,
\begin{equation}\label{eq:derivativeop}
    \|\partial^\gamma H_t\|_{L^2(dw)\to L^2(dw)}
    \leq C_\gamma t^{-|\gamma|/2},
    \qquad t>0.
\end{equation}
Moreover, for all $\mathbf{x},\mathbf{y}\in\mathbb R^N$
and $0<u\leq v$,
\begin{equation}\label{eq:timecomparison}
    h_u(\mathbf{x},\mathbf{y})
    \leq \Big(\frac vu\Big)^{\mathbf{N}/2}
    h_v(\mathbf{x},\mathbf{y}).
\end{equation}
\end{lemma}

\begin{proof}
Estimate~\eqref{eq:derivative} is a special case
of~\eqref{eq:heat-mixed-domination}.

For $f\in C_c^\infty(\mathbb R^N)$,~\eqref{eq:derivative} yields
\[
    |\partial^\gamma H_tf(\mathbf{x})|
    \leq C_\gamma t^{-|\gamma|/2}
    \int_{\mathbb R^N}
    h_{2t}(\mathbf{x},\mathbf{y})|f(\mathbf{y})|
    \,dw(\mathbf{y}).
\]
By the $L^2(dw)$-contractivity of $H_{2t}$, it follows that
\[
    \|\partial^\gamma H_tf\|_{L^2(dw)}
    \leq C_\gamma t^{-|\gamma|/2}\|f\|_{L^2(dw)}.
\]
The density of $C_c^\infty(\mathbb R^N)$ in $L^2(dw)$
gives the bounded extension asserted
in~\eqref{eq:derivativeop}.

Finally, the expression
$\|\mathbf{x}\|^2+\|\mathbf{y}\|^2
-2\langle\mathbf{x},\eta\rangle$ is nonnegative on
$\operatorname{supp}\mu_{\mathbf{y}}$. Thus, for $0<u\leq v$,
\[
    \exp\Big(
    -\frac{\|\mathbf{x}\|^2+\|\mathbf{y}\|^2
    -2\langle\mathbf{x},\eta\rangle}{4u}
    \Big)
    \leq
    \exp\Big(
    -\frac{\|\mathbf{x}\|^2+\|\mathbf{y}\|^2
    -2\langle\mathbf{x},\eta\rangle}{4v}
    \Big).
\]
Applying~\eqref{eq:heat-positive-representation} and comparing
 $u^{-\mathbf{N}/2}$ and $v^{-\mathbf{N}/2}$,
we obtain~\eqref{eq:timecomparison}.
\end{proof}

By Lemma~\ref{lem:closability-lp}, we regard
$\partial^\gamma$ as a closed operator in $L^2(dw)$.
For $f\in L^2(dw)$, choose
$f_n\in\mathcal S(\mathbb R^N)$ such that
$f_n\to f$ in $L^2(dw)$. Since $H_t$ preserves
$\mathcal S(\mathbb R^N)$, estimate~\eqref{eq:derivativeop}
shows that
\[
    H_tf_n\longrightarrow H_tf,
    \qquad
    (\partial^\gamma H_tf_n)_{n\geq1}
    \text{ is Cauchy in }L^2(dw).
\]
The closedness of $\partial^\gamma$ implies that
$H_tf\in\operatorname{Dom}_2(\partial^\gamma)$.

Let $\mathcal H$ be the union of the reflection hyperplanes
corresponding to roots of positive multiplicity, as in~\eqref{eq:H}, and set
\[
    E_\rho
    =
    \{\mathbf{x}\in\mathbb R^N:
      \operatorname{dist}(\mathbf{x},\mathcal H)<\rho\},
    \qquad \rho>0.
\]
If $\mathcal H=\varnothing$, we set $E_\rho=\varnothing$.

\begin{lemma}\label{lem:strip}
There is a constant $C>0$ such that for every
$\mathbf{z}\in\mathbb R^N$ and  for all $0<\rho\leq s$, we have
\begin{equation}\label{eq:strip}
    w(E_\rho\cap B(\mathbf{z},s))
    \leq C\frac{\rho}{s}w(B(\mathbf{z},s)).
\end{equation}
Moreover, there is a constant $C>0$
such that for all $t>0$ and $0<\rho\leq \sqrt{t}$,
\begin{equation}\label{eq:heatstrip}
    \|\mathbf{1}_{E_\rho}H_{t}\|_{L^2(dw)\to L^2(dw)}
    \leq C\Big(\frac{\rho}{\sqrt{t}}\Big)^{1/2}.
\end{equation}
\end{lemma}

\begin{proof}
If $\mathcal H=\varnothing$, both assertions are immediate.
Assume that $\mathcal H\neq\varnothing$. Fix
$\mathbf{z}\in\mathbb R^N$ and $0<\rho\leq s$.
For every $\mathbf{u}\in B(\mathbf{z},s)$ and $\alpha\in R$,
we have
\[
    |\langle\mathbf{u},\alpha\rangle|
    \leq |\langle\mathbf{z},\alpha\rangle|+\|\alpha\|s.
\]
By the definition of $dw$, it follows that
\begin{align*}
    w(E_\rho\cap B(\mathbf{z},s))
    &=
    \int_{E_\rho\cap B(\mathbf{z},s)}
    \prod_{\alpha\in R}
    |\langle\mathbf{u},\alpha\rangle|^{k(\alpha)}
    \,d\mathbf{u}\leq
    C|E_\rho\cap B(\mathbf{z},s)|
    \prod_{\alpha\in R}
    \bigl(|\langle\mathbf{z},\alpha\rangle|+s\bigr)^{k(\alpha)},
\end{align*}
where $|\cdot|$ denotes the Lebesgue measure.

For each $\alpha\in R$ with $k(\alpha)>0$ we have
\[
    \left|
    B(\mathbf{z},s)\cap
    \bigl\{\mathbf{u}:
    |\langle\mathbf{u},\alpha\rangle|<\rho\|\alpha\|\bigr\}
    \right|
    \leq C_N\rho s^{N-1}.
\]
Indeed, the interval in the normal direction has length at most
$2\rho\|\alpha\|$, whereas each section of the ball parallel to
$\alpha^\perp$ has the Lebesgue measure at most $C_Ns^{N-1}$.
Since $E_\rho$ is the union of these strips and $R$ is finite,
\[
    |E_\rho\cap B(\mathbf{z},s)|\leq C\rho s^{N-1}.
\]
Consequently, by~\eqref{eq:volume-comparison},
\begin{align*}
    w(E_\rho\cap B(\mathbf{z},s))
    &\leq
    C\rho s^{N-1}
    \prod_{\alpha\in R}
    \bigl(|\langle\mathbf{z},\alpha\rangle|+s\bigr)^{k(\alpha)}\leq C\frac{\rho}{s}w(B(\mathbf{z},s)),
\end{align*}
which proves~\eqref{eq:strip}. 

In order to prove~\eqref{eq:heatstrip}, we first show that
\begin{equation}\label{eq:heatstrip-mass}
    \sup_{\mathbf{y}\in\mathbb R^N}
    \int_{E_\rho}h_t(\mathbf{x},\mathbf{y})\,dw(\mathbf{x})
    \leq C\frac{\rho}{\sqrt t},
    \qquad 0<\rho\leq\sqrt t.
\end{equation}
Fix $t>0$ and $\mathbf{y}\in\mathbb R^N$.
For $n\in\mathbb N_0$, let
\[
    U_n
    =
    \{\mathbf{x}\in\mathbb R^N:
    d(\mathbf{x},\mathbf{y})<2^n\sqrt t\}
    =
    \bigcup_{\sigma\in G}B(\sigma(\mathbf{y}),2^n\sqrt t).
\]
By~\eqref{eq:strip}, the $G$-invariance of $dw$,
and~\eqref{eq:volume-growth}, for $0<\rho\leq \sqrt t$,  we obtain
\begin{equation}\label{eq:w_E_rho}
\begin{split}
    w(E_\rho\cap U_n)
    &\leq
    \sum_{\sigma\in G}
    w(E_\rho\cap B(\sigma(\mathbf{y}),2^n\sqrt t))\leq C\frac{\rho}{2^n\sqrt t}w(B(\mathbf{y},2^n\sqrt t))\\&\leq C\frac{\rho}{\sqrt t}
    2^{n(\mathbf{N}-1)}w(B(\mathbf{y},\sqrt t)).
\end{split}
\end{equation}
On the other hand (see~\eqref{eq:heat_euclidean_decay}), 
\[
    h_t(\mathbf{x},\mathbf{y})
    \leq \frac{C}{w(B(\mathbf{y},\sqrt t))}
    \exp\Big(-c\frac{d(\mathbf{x},\mathbf{y})^2}{t}\Big).
\]
We integrate this estimate over $E_\rho\cap U_0$ and
$E_\rho\cap(U_n\setminus U_{n-1})$, $n\geq1$, then we use~\eqref{eq:w_E_rho}. We get
\begin{align*}
    \int_{E_\rho}h_t(\mathbf{x},\mathbf{y})\,dw(\mathbf{x})
    &\leq
    \frac{C}{w(B(\mathbf{y},\sqrt t))}
    \left(
    w(E_\rho\cap U_0)
    +\sum_{n=1}^{\infty}
    e^{-c4^{n-1}}w(E_\rho\cap U_n)
    \right)\\
    &\leq
    C\frac{\rho}{\sqrt t}
    \left(
    1+\sum_{n=1}^{\infty}
    e^{-c4^{n-1}}2^{n(\mathbf{N}-1)}
    \right)
    \leq C\frac{\rho}{\sqrt t}.
\end{align*}
The constants are independent of $\mathbf{y}$, $\rho$, and $t$.
This proves~\eqref{eq:heatstrip-mass}.

Recall that the integral kernel of $\mathbf{1}_{E_\rho}H_t$
is $\mathbf{1}_{E_\rho}(\mathbf{x})
h_t(\mathbf{x},\mathbf{y})$. We have
\[
    \sup_{\mathbf{x}\in\mathbb R^N}
    \int_{\mathbb R^N}
    \mathbf{1}_{E_\rho}(\mathbf{x})
    h_t(\mathbf{x},\mathbf{y})\,dw(\mathbf{y})
    \leq1.
\]
Combining this estimate with~\eqref{eq:heatstrip-mass} we obtain
\begin{equation}\label{eq:one_E_rho}
    \|\mathbf{1}_{E_\rho}H_t\|_{L^2(dw)\to L^2(dw)}
    \leq C\Big(\frac{\rho}{\sqrt t}\Big)^{1/2},
    \qquad 0<\rho\leq\sqrt t.
\end{equation}
If $\rho>\sqrt t$, the  bound 
\[
    \|\mathbf{1}_{E_\rho}H_t\|_{L^2(dw)\to L^2(dw)}\leq  \|H_t\|_{L^2(dw)\to L^2(dw)}
    \leq1\leq\Big(\frac{\rho}{\sqrt t}\Big)^{1/2}.
\]
Thus the bound holds for all $\rho,t>0$.
\end{proof}

\subsection{Adjoint operators to \texorpdfstring{$\partial^{\beta}$}{partialBeta} }

Choose an even function $\chi\in C^\infty(\mathbb R)$ such that
$0\leq\chi\leq1$, $\chi=0$ on $[-1,1]$, and $\chi=1$
on $\mathbb R\setminus(-2,2)$. For $\rho>0$, set
\begin{equation}\label{eq:cutoff}
    \eta_\rho(\mathbf{x})
    =
    \prod_{{\alpha\in R,\, k(\alpha)>0}}
    \chi\Big(
    \frac{\langle\mathbf{x},\alpha\rangle}{\rho\|\alpha\|}
    \Big).
\end{equation}
The empty product is understood to be $1$. Then
$\eta_\rho=0$ on $E_\rho$, $\eta_\rho=1$ on
$\mathbb R^N\setminus E_{2\rho}$, and, for every
$\nu\in\mathbb N_0^N$,
\[
    |\partial^\nu\eta_\rho(\mathbf{x})|
    \leq C_\nu\rho^{-|\nu|},
    \qquad \mathbf{x}\in\mathbb R^N.
\]

Throughout this part, we fix $\beta\in\mathbb N_0^N$ with
$|\beta|\geq1$. We denote by $(\partial^\beta)^*$ the adjoint of the
closed operator $\partial^\beta$ in $L^2(dw)$
provided by Lemma~\ref{lem:closability-lp}.

\begin{lemma}\label{lem:adjoint}
Let $\rho>0$ and $g\in C^\infty(\mathbb R^N)$.
Assume that $\partial^\gamma g\in L^2(dw)$ for every
multi-index $\gamma\leq\beta$. Then
$\eta_\rho g\in\operatorname{Dom}_2((\partial^\beta)^*)$ and
\begin{equation}\label{eq:adjoint}
    (\partial^\beta)^*(\eta_\rho g)(\mathbf{x})
    =
    (-1)^{|\beta|}w(\mathbf{x})^{-1}
    \partial^\beta(w\eta_\rho g)(\mathbf{x}),
    \qquad \mathbf{x}\notin\mathcal H.
\end{equation}
The expression on the right-hand side is extended by zero
on $\mathcal H$. Moreover,
\begin{equation}\label{eq:adjointbound}
    \|(\partial^\beta)^*(\eta_\rho g)\|_{L^2(dw)}
    \leq C
    \sum_{\gamma\leq\beta}
    \rho^{-|\beta|+|\gamma|}
    \|\partial^\gamma g\|_{L^2(dw)}.
\end{equation}
\end{lemma}

\begin{proof}
For $\mathbf{x}\notin E_\rho$ and every $\alpha\in R$
with $k(\alpha)>0$, we have
$
    |\langle\mathbf{x},\alpha\rangle|
    \geq \rho\|\alpha\|
$.
The function
$\mathbf{x}\mapsto|\langle\mathbf{x},\alpha\rangle|^{k(\alpha)}$
is smooth outside $\alpha^\perp$. For every multi-index $\mu$,
its derivatives satisfy
\begin{align*}
    \left|
    \partial^\mu
    |\langle\mathbf{x},\alpha\rangle|^{k(\alpha)}
    \right|
    &\leq
    C_{\mu,k(\alpha)}\|\alpha\|^{|\mu|}
    |\langle\mathbf{x},\alpha\rangle|^{k(\alpha)-|\mu|}\leq
    C_{\mu,k(\alpha)}\rho^{-|\mu|}
    |\langle\mathbf{x},\alpha\rangle|^{k(\alpha)},
    \qquad \mathbf{x}\notin E_\rho.
\end{align*}
Applying Leibniz' rule to $w$ (see~\eqref{eq:dunkl-measure})
we therefore obtain
\[
    |\partial^\nu w(\mathbf{x})|
    \leq C_\nu\rho^{-|\nu|}w(\mathbf{x}),
    \qquad \mathbf{x}\notin E_\rho,
    \quad \nu\in\mathbb N_0^N,
\]
where $C_\nu$ may depend on $R$ and $k$, but is independent
of $\mathbf{x}$ and $\rho$.
Together with the estimates for $\eta_\rho$ and Leibniz' rule,
this gives, for every $\delta\leq\beta$,
\begin{equation}\label{eq:adjoint-formal-bound}
    \big\|w^{-1}\partial^\delta(w\eta_\rho g)\big\|_{L^2(dw)}
    \leq C_\delta
    \sum_{\gamma\leq\delta}
    \rho^{-|\delta|+|\gamma|}
    \|\partial^\gamma g\|_{L^2(dw)}.
\end{equation}
These expressions vanish on $E_\rho\setminus\mathcal H$
and are set equal to zero on $\mathcal H$.

We now turn to prove that $\eta_\rho g$ belongs to $\operatorname{Dom}_2((\partial^\beta)^*)$.  Choose
$\zeta\in C_c^\infty(\mathbb R^N)$ such that
$0\leq\zeta\leq1$ and $\zeta=1$ on $B(\mathbf{0},1)$,
and set $\zeta_n(\mathbf{x})=\zeta(\mathbf{x}/n)$.
Since $\zeta_n\eta_\rho g$ has compact support disjoint
from $\mathcal H$, integration by parts gives
\[
    \langle\partial^\beta f,\zeta_n\eta_\rho g\rangle_{L^2(dw)}
    =
    \left\langle
    f,(-1)^{|\beta|}
    w^{-1}\partial^\beta(w\zeta_n\eta_\rho g)
    \right\rangle_{L^2(dw)},
    \qquad f\in\mathcal S(\mathbb R^N).
\]
The function on the right belongs to $L^2(dw)$
by~\eqref{eq:adjoint-formal-bound} and Leibniz' rule.
Since $\partial^\beta$ is the closure of its restriction
to $\mathcal S(\mathbb R^N)$
(see Lemma~\ref{lem:closability-lp}),
the identity extends to every
$f\in\operatorname{Dom}_2(\partial^\beta)$.
Consequently,
$\zeta_n\eta_\rho g\in\operatorname{Dom}_2((\partial^\beta)^*)$
and
\[
    (\partial^\beta)^*(\zeta_n\eta_\rho g)
    =
    (-1)^{|\beta|}
    w^{-1}\partial^\beta(w\zeta_n\eta_\rho g).
\]
By dominated convergence,
$\zeta_n\eta_\rho g\to\eta_\rho g$ in $L^2(dw)$.
Moreover,
\begin{align*}
    w^{-1}\partial^\beta(w\zeta_n\eta_\rho g)
    &=
    \zeta_n w^{-1}\partial^\beta(w\eta_\rho g)+
    \sum_{0<\nu\leq\beta}
    \binom{\beta}{\nu}
    (\partial^\nu\zeta_n)
    w^{-1}\partial^{\beta-\nu}(w\eta_\rho g).
\end{align*}
The first term converges in $L^2(dw)$ to
$w^{-1}\partial^\beta(w\eta_\rho g)$ by dominated convergence
and~\eqref{eq:adjoint-formal-bound}.
Furthermore, for every $0<\nu\leq\beta$, we have
\begin{align*}
    &\big\|
    (\partial^\nu\zeta_n)
    w^{-1}\partial^{\beta-\nu}(w\eta_\rho g)
    \big\|_{L^2(dw)}\leq
    C_\nu n^{-|\nu|}
    \sum_{\gamma\leq\beta-\nu}
    \rho^{-|\beta-\nu|+|\gamma|}
    \|\partial^\gamma g\|_{L^2(dw)}
    \longrightarrow0.
\end{align*}
The closedness of $(\partial^\beta)^*$ now yields
$\eta_\rho g\in\operatorname{Dom}_2((\partial^\beta)^*)$
and~\eqref{eq:adjoint} holds.
Finally,~\eqref{eq:adjointbound} follows from
\eqref{eq:adjoint-formal-bound} with $\delta=\beta$.
\end{proof}

\subsection{Cotlar-Knapp-Stein lemma - verification of assumptions}

By~\eqref{eq:derivativeop}, the integral
in~\eqref{eq:riesz-dyadic-pieces} defines a bounded
operator on $L^2(dw)$ extending $S_j$.
We denote this extension by the same symbol. By
\eqref{eq:derivativeop}, we have
\begin{equation}\label{eq:Ssmooth}
    \|S_j\|_{L^2(dw)\to L^2(dw)}\leq C,
    \qquad
    \|\partial^\gamma S_j\|_{L^2(dw)\to L^2(dw)}
    \leq C_\gamma 2^{-j|\gamma|/2},
    \qquad \gamma\in\mathbb N_0^N.
\end{equation}
Indeed, for $f\in\mathcal S(\mathbb R^N)$, differentiation
under the integral in~\eqref{eq:riesz-dyadic-pieces} gives
\begin{align*}
    \|\partial^\gamma S_jf\|_{L^2(dw)}
    &\leq
    C_\gamma
    \int_{2^j}^{2^{j+1}}
    t^{|\beta|/2-1}
    t^{-(|\beta|+|\gamma|)/2}\,dt\,
    \|f\|_{L^2(dw)}\leq
    C_\gamma 2^{-j|\gamma|/2}\|f\|_{L^2(dw)}.
\end{align*}
The assertion for arbitrary $f\in L^2(dw)$ follows
by approximation in $\mathcal S(\mathbb R^N)$
and Lemma~\ref{lem:closability-lp}.

We will also use a pointwise estimate for $S_j$.
By~\eqref{eq:derivative} and~\eqref{eq:timecomparison},
\begin{equation}\label{eq:Sdom}
    |S_jf(\mathbf{x})|
    \leq
    C\int_{2^j}^{2^{j+1}}
    H_{2t}(|f|)(\mathbf{x})\,\frac{dt}{t}
    \leq C H_{2^{j+2}}(|f|)(\mathbf{x}) \quad \text{for } f\in L^2(dw).
\end{equation}
Here the constants are independent of $j$.

Moreover, Lemma~\ref{lem:strip} gives
\begin{equation}\label{eq:Sstrip}
    \|\mathbf{1}_{E_{2\rho}}S_j\|_{L^2(dw)\to L^2(dw)}
    \leq C\Big(\frac{\rho}{2^{j/2}}\Big)^{1/2},
    \qquad 0<\rho\leq2^{j/2}.
\end{equation}

\begin{theorem}\label{thm:cotlar}
There is a constant $C>0$ such that for all $i,j\in\mathbb Z$,
\begin{align}
    \|S_iS_j^*\|_{L^2(dw)\to L^2(dw)}
    &\leq C2^{-|\beta||i-j|/2},\label{eq:first}\\
    \|S_i^*S_j\|_{L^2(dw)\to L^2(dw)}
    &\leq C2^{-|i-j|/8}.\label{eq:second}
\end{align}
\end{theorem}

\begin{proof}
We first verify that, for $t,s>0$,
\begin{equation}\label{eq:asserted_identity}
    (\partial^\beta H_t)(\partial^\beta H_s)^*
    =
    (\partial^\beta H_{(t+s)/2})
    (\partial^\beta H_{(t+s)/2})^*.
\end{equation}
Choose $0<b<\min(t,s)$. By the semigroup property,
\[
    \partial^\beta H_t=(\partial^\beta H_b)H_{t-b},
    \qquad
    \partial^\beta H_s=(\partial^\beta H_b)H_{s-b}.
\]
All these compositions are bounded operators on $L^2(dw)$.
Since $H_t$ is self-adjoint, both sides of~\eqref{eq:asserted_identity} equal
$  (\partial^\beta H_b)H_{t+s-2b}(\partial^\beta H_b)^*$, which gives \eqref{eq:asserted_identity}.

Now~\eqref{eq:derivativeop} implies
\[
    \|(\partial^\beta H_t)(\partial^\beta H_s)^*\|_{L^2(dw)\to L^2(dw)}
    \leq C(t+s)^{-|\beta|}.
\]
Assume that $i\leq j$. Applying~\eqref{eq:riesz-dyadic-pieces}, we obtain
\begin{align*}
    \|S_iS_j^*\|_{L^2(dw)\to L^2(dw)}
    &\leq
    C\int_{2^i}^{2^{i+1}}\int_{2^j}^{2^{j+1}}
    \frac{t^{|\beta|/2-1}s^{|\beta|/2-1}}
    {(t+s)^{|\beta|}}\,ds\,dt\leq
    C2^{i|\beta|/2}2^{j|\beta|/2}2^{-j|\beta|}
    =C2^{-|\beta|(j-i)/2}.
\end{align*}
This proves~\eqref{eq:first} for $i\leq j$.
The other case follows by taking adjoints.

To prove~\eqref{eq:second}, assume again that $i\leq j$.
Using the cutoff function $\eta$ at scale $2^{(i+j)/4}$, we write
\[
    S_i^*S_j
    =
    S_i^*(1-\eta_{2^{(i+j)/4}})S_j
    +S_i^*\eta_{2^{(i+j)/4}}S_j.
\]
Since $0\leq\eta_{2^{(i+j)/4}}\leq1$ and
$\eta_{2^{(i+j)/4}}=1$ outside $E_{2^{1+(i+j)/4}}$,
we have
\[
    |(1-\eta_{2^{(i+j)/4}})S_jf|
    \leq \mathbf{1}_{E_{2^{1+(i+j)/4}}}|S_jf|,
    \qquad f\in L^2(dw).
\]
Moreover, $i\leq j$ implies $2^{(i+j)/4}\leq2^{j/2}$,
so we may apply~\eqref{eq:Sstrip} with
$\rho=2^{(i+j)/4}$. Together with the uniform bound for
$S_i^*$ following from~\eqref{eq:Ssmooth}, this yields
\begin{align*}
    &\|S_i^*(1-\eta_{2^{(i+j)/4}})S_jf\|_{L^2(dw)}
    \leq C\|(1-\eta_{2^{(i+j)/4}})S_jf\|_{L^2(dw)}\leq C\|\mathbf{1}_{E_{2^{1+(i+j)/4}}}S_jf\|_{L^2(dw)}\\
    &\leq C\Big(\frac{2^{(i+j)/4}}{2^{j/2}}\Big)^{1/2}
    \|f\|_{L^2(dw)}=C2^{-(j-i)/8}\|f\|_{L^2(dw)}.
\end{align*}
Consequently,
\begin{equation}\label{eq:near}
    \|S_i^*(1-\eta_{2^{(i+j)/4}})S_j\|_{L^2(dw)\to L^2(dw)}
    \leq C2^{-(j-i)/8}.
\end{equation}

We now turn to estimate $\|S_i^*\eta_{2^{(i+j)/4}}S_j\|_{L^2(dw)\to L^2(dw)}$. Let $f\in\mathcal S(\mathbb R^N)$. Since the heat semigroup
preserves the Schwartz class and is continuous in its topology
for positive times, we have $S_jf\in\mathcal S(\mathbb R^N)$.
By Lemma~\ref{lem:adjoint} and~\eqref{eq:Ssmooth},
\[
    \eta_{2^{(i+j)/4}}S_jf
    \in\operatorname{Dom}_2((\partial^\beta)^*)
\]
and
\begin{equation}\label{eq:S_j_1}
    \|(\partial^\beta)^*(\eta_{2^{(i+j)/4}}S_jf)\|_{L^2(dw)}
    \leq
    C\sum_{\gamma\leq\beta}
    2^{-(i+j)(|\beta|-|\gamma|)/4}
    2^{-j|\gamma|/2}\|f\|_{L^2(dw)}.
\end{equation}
For $v\in\operatorname{Dom}_2((\partial^\beta)^*)$, we have
\[
    (\partial^\beta H_t)^*v=H_t(\partial^\beta)^*v.
\]
Indeed, this follows by pairing with an arbitrary function
in $L^2(dw)$, using self-adjointness of $H_t$ and
$H_t(L^2(dw))\subseteq\operatorname{Dom}_2(\partial^\beta)$.
Consequently, by~\eqref{eq:riesz-dyadic-pieces} and the contractivity of $H_t$,
\begin{align*}
    \|S_i^*v\|_{L^2(dw)}
    &\leq
    C\int_{2^i}^{2^{i+1}}t^{|\beta|/2-1}\,dt\,
    \|(\partial^\beta)^*v\|_{L^2(dw)}\leq C2^{i|\beta|/2}
    \|(\partial^\beta)^*v\|_{L^2(dw)}.
\end{align*}
Applying this estimate to
$v=\eta_{2^{(i+j)/4}}S_jf$ and using~\eqref{eq:S_j_1} we obtain
\begin{align*}
    &\|S_i^*\eta_{2^{(i+j)/4}}S_jf\|_{L^2(dw)}
    \leq
    C\sum_{\gamma\leq\beta}
    2^{i|\beta|/2}
    2^{-(i+j)(|\beta|-|\gamma|)/4}
    2^{-j|\gamma|/2}\|f\|_{L^2(dw)}\\
    &=
    C\sum_{\gamma\leq\beta}
    2^{-(j-i)(|\beta|+|\gamma|)/4}\|f\|_{L^2(dw)}\leq
    C2^{-(j-i)|\beta|/4}\|f\|_{L^2(dw)}.
\end{align*}
By density, the same estimate holds for every $f\in L^2(dw)$.
Combining it with~\eqref{eq:near} and using $|\beta|\geq1$,
we get
\[
    \|S_i^*S_j\|_{L^2(dw)\to L^2(dw)}
    \leq C2^{-(j-i)/8}.
\]
Taking adjoints proves~\eqref{eq:second} also for $j<i$.
\end{proof}

\subsection{Proof of Theorem~\ref{teo:main_main} for $p=2$}\label{proof_p=2}
\begin{proof}[Proof of Theorem~\ref{teo:main_main}, case $p=2$]
By Theorem~\ref{thm:cotlar},
\[
    \sup_{i\in\mathbb Z}
    \sum_{j\in\mathbb Z}
    \|S_iS_j^*\|_{L^2(dw)\to L^2(dw)}^{1/2}<\infty,
    \qquad
    \sup_{i\in\mathbb Z}
    \sum_{j\in\mathbb Z}
    \|S_i^*S_j\|_{L^2(dw)\to L^2(dw)}^{1/2}<\infty.
\]
The Cotlar--Knapp--Stein lemma (see, e.g.,~\cite[Lemma 4.5.1]{Grafakos})
therefore implies that the series
$\sum_{j\in\mathbb Z}S_j$ converges strongly in $L^2(dw)$
to a bounded operator, which we denote by $\mathcal R_\beta$.
In particular,
\begin{equation}\label{eq:uniformsum}
    \sup_{\substack{p,q\in\mathbb Z\\p\leq q}}
    \left\|\sum_{j=p}^qS_j\right\|_{L^2(dw)\to L^2(dw)}
    \leq C.
\end{equation}
 We need to verify that $\mathcal R_{\beta}f$ coincides with $\partial^\beta (-\Delta_k)^{-|\beta|/2}f$ for $f\in\mathcal D$. 
Let $f\in\mathcal D$. Since $\mathcal F_kf$ is smooth
and supported in a compact set disjoint from the origin,
the functions
\[
    \mathcal F_k(H_tf)(\xi)
    =e^{-t\|\xi\|^2}\mathcal F_kf(\xi)
\]
are uniformly bounded in every Schwartz seminorm for
$0<t\leq1$ and decay exponentially in every such seminorm
as $t\to\infty$.
The continuity of $\mathcal F_k^{-1}$ on
$\mathcal S(\mathbb R^N)$ and $|\beta|>0$ imply that the integral 
\[
  \Gamma(|\beta|/2)^{-1}  \int_0^\infty t^{|\beta|/2-1}H_tf\,dt
\]
converges in $\mathcal S(\mathbb R^N)$ to $(-\Delta_k)^{-|\beta|/2}f$.
We may therefore differentiate under the integral.
By~\eqref{eq:riesz-dyadic-pieces} and
Lemma~\ref{lem:fractional-heat-representation}, we obtain
\begin{equation}\label{eq:identification}
\begin{aligned}
    \mathcal R_\beta f
    &=
    \frac{1}{\Gamma(|\beta|/2)}
    \int_0^\infty
    t^{|\beta|/2-1}\partial^\beta H_tf\,dt=
    \partial^\beta(-\Delta_k)^{-|\beta|/2}f,
    \qquad f\in\mathcal D.
\end{aligned}
\end{equation}
Since $\mathcal D$ is dense in $L^2(dw)$, this proves
the asserted bounded extension.
\end{proof}

\section{\texorpdfstring{$L^p(dw)$}{Lp} estimates for mixed-type derivatives Riesz transforms}
\label{sec:ordinary-riesz-lp}

We now prove the $L^p(dw)$ estimates in
Theorem~\ref{teo:main_main}. We use the Dunkl--Calder\'on--Zygmund criterion
recalled in Proposition~\ref{prop:dunkl-cz-criterion}.
The $L^2(dw)$ boundedness required in that proposition has
already been proved. It remains to estimate the kernel and
justify the representation \eqref{eq:representation} of the operator.
We retain the notation $\mathcal R_\beta$ for the bounded
extension of $\partial^\beta(-\Delta_k)^{-|\beta|/2}$
to $L^2(dw)$.

\begin{proposition}\label{prop:ordinary-riesz-kernel}
Let $\beta\in\mathbb N_0^N$, $|\beta|\geq1$.
For $d(\mathbf{x},\mathbf{y})>0$, the integral
\begin{equation}\label{eq:ordinary-riesz-kernel}
    K_\beta(\mathbf{x},\mathbf{y})
    =
    \frac{1}{\Gamma(|\beta|/2)}
    \int_0^\infty
       t^{|\beta|/2-1}
       \partial_{\mathbf{x}}^\beta
       h_t(\mathbf{x},\mathbf{y})\,dt
\end{equation}
converges absolutely and defines a smooth function.
Moreover,
\begin{equation}\label{eq:ordinary-riesz-kernel-size}
    |K_\beta(\mathbf{x},\mathbf{y})|
    \leq
    \frac{C_\beta}{w(B(\mathbf{x},d(\mathbf{x},\mathbf{y})))}
    \frac{d(\mathbf{x},\mathbf{y})}{\|\mathbf{x}-\mathbf{y}\|},
\end{equation}
and
\begin{equation}\label{eq:ordinary-riesz-kernel-gradient}
    \|\nabla_{\mathbf{x}}K_\beta(\mathbf{x},\mathbf{y})\|
    +\|\nabla_{\mathbf{y}}K_\beta(\mathbf{x},\mathbf{y})\|
    \leq
    \frac{C_\beta}
    {\|\mathbf{x}-\mathbf{y}\|\,
     w(B(\mathbf{x},d(\mathbf{x},\mathbf{y})))}.
\end{equation}
Set $K_\beta=0$ on $\{d(\mathbf{x},\mathbf{y})=0\}$.
For bounded, compactly supported functions $f,g$
with disjoint supports, we have
\begin{equation}\label{eq:ordinary-riesz-kernel-pairing}
    \langle\mathcal R_\beta f,g\rangle_{L^2(dw)}
    =
    \int_{\mathbb R^N}\int_{\mathbb R^N}
       K_\beta(\mathbf{x},\mathbf{y})f(\mathbf{y})
       \overline{g(\mathbf{x})}\,dw(\mathbf{y})\,dw(\mathbf{x}),
\end{equation}
where the double integral is absolutely convergent.
\end{proposition}

\begin{proof}
In order to prove \eqref{eq:ordinary-riesz-kernel-size} and \eqref{eq:ordinary-riesz-kernel-gradient}, we fix $\mathbf{x},\mathbf{y}\in\mathbb R^N$ such that
$d(\mathbf{x},\mathbf{y})>0$.
By~\eqref{eq:heat-mixed-euclidean} and the change
of variables $t=r^2$, it is enough to estimate
\[
J:= \int_0^\infty
    \frac{e^{-c\,d(\mathbf{x},\mathbf{y})^2/r^2}}
         {w(B(\mathbf{x},r))}
    \left(1+\frac{\|\mathbf{x}-\mathbf{y}\|}{r}\right)^{-2}
    \frac{dr}{r^{q+1}},
    \qquad q=0,1.
\]
We split this integral as follows:
\begin{equation}\label{eq:splitting_3_int}
    \int_0^\infty
    =
    \int_0^{d(\mathbf{x},\mathbf{y})}
    +
    \int_{d(\mathbf{x},\mathbf{y})}^{\|\mathbf{x}-\mathbf{y}\|}
    +
    \int_{\|\mathbf{x}-\mathbf{y}\|}^\infty=:J_1+J_2+J_3.
\end{equation}
When dealing with $J_1$, $J_2$, and $J_3$, we use the following estimate, which comes from ~\eqref{eq:volume-growth}: 
\[
    \frac{1}{w(B(\mathbf{x},r))}
    \leq
    \frac{C}{w(B(\mathbf{x},d(\mathbf{x},\mathbf{y})))}
    \begin{cases}
        \displaystyle
        \left(\frac{d(\mathbf{x},\mathbf{y})}{r}\right)^{\mathbf N},
        &0<r\leq d(\mathbf{x},\mathbf{y}),\\[2mm]
        \displaystyle
        \frac{d(\mathbf{x},\mathbf{y})}{r},
        &r\geq d(\mathbf{x},\mathbf{y}),
    \end{cases}
\]
where the second estimate uses $N\geq1$.
Consequently,
\begin{align*}
    & J_1\leq
    \frac{C\,d(\mathbf{x},\mathbf{y})^{\mathbf N}}
         {\|\mathbf{x}-\mathbf{y}\|^2
          w(B(\mathbf{x},d(\mathbf{x},\mathbf{y})))}
    \int\limits_0^{d(\mathbf{x},\mathbf{y})}
        r^{1-q-\mathbf N}
        e^{-c\,d(\mathbf{x},\mathbf{y})^2/r^2}\,dr\\
    &\quad=
    \frac{C\,d(\mathbf{x},\mathbf{y})^{2-q}}
         {\|\mathbf{x}-\mathbf{y}\|^2
          w(B(\mathbf{x},d(\mathbf{x},\mathbf{y})))}
    \int_0^1 v^{1-q-\mathbf N}e^{-c/v^2}\,dv\leq
    \frac{C\,d(\mathbf{x},\mathbf{y})^{2-q}}
         {\|\mathbf{x}-\mathbf{y}\|^2
          w(B(\mathbf{x},d(\mathbf{x},\mathbf{y})))}.
\end{align*}
For the second integral in~\eqref{eq:splitting_3_int}, we obtain
\begin{align*}
    & J_2\leq
    \frac{C\,d(\mathbf{x},\mathbf{y})}
         {\|\mathbf{x}-\mathbf{y}\|^2
          w(B(\mathbf{x},d(\mathbf{x},\mathbf{y})))}
    \int_{d(\mathbf{x},\mathbf{y})}^{\|\mathbf{x}-\mathbf{y}\|}
        \frac{dr}{r^q}.
\end{align*}
Finally, for the last integral in~\eqref{eq:splitting_3_int},
\begin{align*}
    &J_3\leq
    \frac{C\,d(\mathbf{x},\mathbf{y})}
         {w(B(\mathbf{x},d(\mathbf{x},\mathbf{y})))}
    \int_{\|\mathbf{x}-\mathbf{y}\|}^\infty
        \frac{dr}{r^{q+2}}\leq
    \frac{C\,d(\mathbf{x},\mathbf{y})}
         {\|\mathbf{x}-\mathbf{y}\|^{q+1}
          w(B(\mathbf{x},d(\mathbf{x},\mathbf{y})))}.
\end{align*}
Combining these estimates gives
\begin{equation}\label{eq:ordinary-riesz-time-estimate}
\begin{split}
    &J \leq
    \frac{C}{w(B(\mathbf{x},d(\mathbf{x},\mathbf{y})))}
    \left(
        \frac{d(\mathbf{x},\mathbf{y})^{2-q}}
             {\|\mathbf{x}-\mathbf{y}\|^2}
        +
        \frac{d(\mathbf{x},\mathbf{y})}
             {\|\mathbf{x}-\mathbf{y}\|^2}
        \int_{d(\mathbf{x},\mathbf{y})}^{\|\mathbf{x}-\mathbf{y}\|}
            \frac{dr}{r^q}
        +
        \frac{d(\mathbf{x},\mathbf{y})}
             {\|\mathbf{x}-\mathbf{y}\|^{q+1}}
    \right).
\end{split}
\end{equation}
For $q=0$, the expression in parentheses is equal to 
\[
    \frac{d(\mathbf{x},\mathbf{y})^2}
         {\|\mathbf{x}-\mathbf{y}\|^2}
    +
    \frac{d(\mathbf{x},\mathbf{y})}
         {\|\mathbf{x}-\mathbf{y}\|^2}
    \bigl(\|\mathbf{x}-\mathbf{y}\|-d(\mathbf{x},\mathbf{y})\bigr)
    +
    \frac{d(\mathbf{x},\mathbf{y})}
         {\|\mathbf{x}-\mathbf{y}\|}
    =
    \frac{2d(\mathbf{x},\mathbf{y})}
         {\|\mathbf{x}-\mathbf{y}\|},
\]
which proves \eqref{eq:ordinary-riesz-kernel-size}. For $q=1$, it is estimated by 
\[
    \frac{d(\mathbf{x},\mathbf{y})}
         {\|\mathbf{x}-\mathbf{y}\|^2}
    \left(
        2+\log\frac{\|\mathbf{x}-\mathbf{y}\|}
                       {d(\mathbf{x},\mathbf{y})}
    \right)
    \leq
    \frac{C}{\|\mathbf{x}-\mathbf{y}\|},
\]
since $\sup_{0<v\leq1}v\log(1/v)<\infty$.
This proves~\eqref{eq:ordinary-riesz-kernel-gradient}.

To justify differentiation under the integral, fix a compact
set $K\subset\{(\mathbf{x},\mathbf{y}):
d(\mathbf{x},\mathbf{y})>0\}$.
By~\eqref{eq:heat-mixed-euclidean}
and~\eqref{eq:volume-growth}, for every
$\mu,\gamma\in\mathbb N_0^N$,
\[
\begin{split}
    &\sup_{(\mathbf{x},\mathbf{y})\in K}
    t^{|\beta|/2-1}
    \left|
        \partial_{\mathbf{x}}^{\beta+\mu}
        \partial_{\mathbf{y}}^\gamma
        h_t(\mathbf{x},\mathbf{y})
    \right|\leq C_{K,\beta,\mu,\gamma}
    \begin{cases}
        t^{-1-(|\mu|+|\gamma|+\mathbf N)/2}e^{-c_K/t},
            &0<t\leq1,\\
        t^{-1-(|\mu|+|\gamma|+N)/2},
            &t\geq1.
    \end{cases}
\end{split}
\]
Both functions on the right are integrable.
Thus $K_\beta$ is smooth on $\{d(\mathbf{x},\mathbf{y})>0\}$.

We now prove~\eqref{eq:ordinary-riesz-kernel-pairing}. Since $dw$ is absolutely continuous with
respect to the Lebesgue measure, the set
$\{(\mathbf{x},\mathbf{y}):d(\mathbf{x},\mathbf{y})=0\}$
has the product $dw\times dw$ measure equal to zero.
The case $q=0$ of~\eqref{eq:ordinary-riesz-time-estimate}
gives
\begin{equation}\label{eq:ordinary-riesz-absolute-time}
    \int_0^\infty t^{|\beta|/2-1}
       |\partial_{\mathbf{x}}^\beta
         h_t(\mathbf{x},\mathbf{y})|\,dt
    \leq
    \frac{C_\beta d(\mathbf{x},\mathbf{y})}
         {\|\mathbf{x}-\mathbf{y}\|\,
          w(B(\mathbf{x},d(\mathbf{x},\mathbf{y})))},
    \qquad d(\mathbf{x},\mathbf{y})>0.
\end{equation}
Moreover, by the $G$-invariance and doubling property
of $dw$, for any $M>0$ we have
\begin{equation}\label{eq:orbit-kernel-integrability}
\begin{split}
    &\int_{\{0<d(\mathbf{x},\mathbf{y})\leq M\}}
       \frac{d(\mathbf{x},\mathbf{y})}
            {w(B(\mathbf{x},d(\mathbf{x},\mathbf{y})))}
       \,dw(\mathbf{y})=
    \sum_{\ell=0}^\infty
    \int_{\{2^{-\ell-1}M<d(\mathbf{x},\mathbf{y})
                         \leq2^{-\ell}M\}}
       \frac{d(\mathbf{x},\mathbf{y})}
            {w(B(\mathbf{x},d(\mathbf{x},\mathbf{y})))}
       \,dw(\mathbf{y})\\
    &\quad\leq
    \sum_{\ell=0}^\infty
       \frac{2^{-\ell}M}
            {w(B(\mathbf{x},2^{-\ell-1}M))}
       \sum_{\sigma\in G}
          w(B(\sigma(\mathbf{x}),2^{-\ell}M))\leq C\sum_{\ell=0}^\infty2^{-\ell}M
    \leq CM.
\end{split}
\end{equation}

Let $f,g$ be bounded functions with disjoint compact
supports. Choose $0<\delta<M$ such that
\[
    \delta\leq\|\mathbf{x}-\mathbf{y}\|\leq M,
    \qquad
    \mathbf{x}\in\operatorname{supp}g,\quad
    \mathbf{y}\in\operatorname{supp}f.
\]
By~\eqref{eq:ordinary-riesz-absolute-time}
and~\eqref{eq:orbit-kernel-integrability},
\begin{equation}\label{eq:ordinary-riesz-pairing-integrability}
\begin{split}
    &\int_{\mathbb R^N}\int_{\mathbb R^N}\int_0^\infty
       t^{|\beta|/2-1}
       |\partial_{\mathbf{x}}^\beta
         h_t(\mathbf{x},\mathbf{y})|
       |f(\mathbf{y})g(\mathbf{x})|
       \,dt\,dw(\mathbf{y})\,dw(\mathbf{x})\\
    &\quad\leq
       \frac{C_\beta}{\delta}\|f\|_{L^\infty}
       \int_{\mathbb R^N}|g(\mathbf{x})|
       \int\limits_{\{0<d(\mathbf{x},\mathbf{y})\leq M\}}
          \frac{d(\mathbf{x},\mathbf{y})}
               {w(B(\mathbf{x},d(\mathbf{x},\mathbf{y})))}
          \,dw(\mathbf{y})\,dw(\mathbf{x})\leq
       C_\beta\frac{M}{\delta}
       \|f\|_{L^\infty}\|g\|_{L^1(dw)}
       <\infty.
\end{split}
\end{equation}
Here we have used only the Euclidean separation
of the supports. Consequently, Fubini's theorem applies even when
the $G$-orbits of the two supports intersect.
Together with~\eqref{eq:riesz-dyadic-pieces}, it gives
\begin{align*}
    &\left\langle\sum_{j=p}^q S_jf,g\right\rangle_{L^2(dw)}=
    \frac{1}{\Gamma(|\beta|/2)}
    \int_{2^p}^{2^{q+1}}
        t^{|\beta|/2-1}
        \langle\partial^\beta H_tf,g\rangle_{L^2(dw)}
        \,dt\\
    &\quad=
    \frac{1}{\Gamma(|\beta|/2)}
    \int_{\mathbb R^N}\int_{\mathbb R^N}
    \left(
        \int_{2^p}^{2^{q+1}}
        t^{|\beta|/2-1}
        \partial_{\mathbf{x}}^\beta
        h_t(\mathbf{x},\mathbf{y})\,dt
    \right)
    f(\mathbf{y})\overline{g(\mathbf{x})}
    \,dw(\mathbf{y})\,dw(\mathbf{x}).
\end{align*}
By the strong convergence of the partial sums to $\mathcal R_\beta$
on $L^2(dw)$, see in Subsection~\ref{proof_p=2}, we have
\[
    \lim_{\substack{p\to-\infty\\q\to\infty}}
    \bigg\langle\sum_{j=p}^q S_jf,g\bigg\rangle_{L^2(dw)}
    =
    \langle\mathcal R_\beta f,g\rangle_{L^2(dw)}.
\]
On the other hand, dominated convergence
and~\eqref{eq:ordinary-riesz-pairing-integrability} give
\begin{align*}
    &\lim_{\substack{p\to-\infty\\q\to\infty}}
    \frac{1}{\Gamma(|\beta|/2)}
    \int_{\mathbb R^N}\int_{\mathbb R^N}
    \left(
        \int_{2^p}^{2^{q+1}}
        t^{|\beta|/2-1}
        \partial_{\mathbf{x}}^\beta
        h_t(\mathbf{x},\mathbf{y})\,dt
    \right)
    f(\mathbf{y})\overline{g(\mathbf{x})}
    \,dw(\mathbf{y})\,dw(\mathbf{x})\\
    &\quad=
    \int_{\mathbb R^N}\int_{\mathbb R^N}
        K_\beta(\mathbf{x},\mathbf{y})
        f(\mathbf{y})\overline{g(\mathbf{x})}
        \,dw(\mathbf{y})\,dw(\mathbf{x}),
\end{align*}
which proves~\eqref{eq:ordinary-riesz-kernel-pairing}.
\end{proof}

\begin{proof}[Completion of the proof of Theorem~\ref{teo:main_main}, case $1\leq p<\infty$] 
The $L^2(dw)$-boundedness has been already proved in Section \ref{proof_p=2}. 
By Proposition~\ref{prop:ordinary-riesz-kernel},
the kernel satisfies~\eqref{eq:dunkl-cz-size}
with $\varepsilon=1$ and represents $\mathcal R_\beta$
on functions with disjoint supports (cf. \eqref{eq:representation}). 
To complete the proof concerning the $L^p(dw)$ boundedness for $1<p<\infty$, and weak type (1,1) estimates, it suffices to verify \eqref{eq:dunkl-cz-regular-x} and \eqref{eq:dunkl-cz-regular-y} for $K_{\beta}(\mathbf x,\mathbf y)$ and apply Proposition \ref{prop:dunkl-cz-criterion}. 

Let $\|\mathbf{x}-\mathbf{x}'\|
\leq d(\mathbf{x},\mathbf{y})/2$.
For every $\mathbf{z}$ on the segment joining
$\mathbf{x}$ and $\mathbf{x}'$, the triangle inequality
for the orbit distance gives
\[
    \tfrac12d(\mathbf{x},\mathbf{y})
    \leq d(\mathbf{z},\mathbf{y})
    \leq\tfrac32d(\mathbf{x},\mathbf{y}),
    \qquad
    \tfrac12\|\mathbf{x}-\mathbf{y}\|
    \leq\|\mathbf{z}-\mathbf{y}\|
    \leq\tfrac32\|\mathbf{x}-\mathbf{y}\|.
\]
Therefore
\[
    w(B(\mathbf{z},d(\mathbf{z},\mathbf{y})))
    \asymp w(B(\mathbf{x},d(\mathbf{x},\mathbf{y}))).
\]
Integrating~\eqref{eq:ordinary-riesz-kernel-gradient}
along this segment, we obtain
\begin{equation}\label{eq:ordinary-riesz-regular-x}
    |K_\beta(\mathbf{x}',\mathbf{y})
       -K_\beta(\mathbf{x},\mathbf{y})|
    \leq
    \frac{C_\beta}{w(B(\mathbf{x},d(\mathbf{x},\mathbf{y})))}
    \frac{\|\mathbf{x}'-\mathbf{x}\|}
         {\|\mathbf{x}-\mathbf{y}\|}.
\end{equation}
If $\|\mathbf{y}-\mathbf{y}'\|
\leq d(\mathbf{x},\mathbf{y})/2$, the same comparisons
hold along the segment joining $\mathbf{y}$ and $\mathbf{y}'$.
In this case the centre of the ball remains $\mathbf{x}$,
and doubling compares its radii. Hence
\begin{equation}\label{eq:ordinary-riesz-regular-y}
    |K_\beta(\mathbf{x},\mathbf{y}')
       -K_\beta(\mathbf{x},\mathbf{y})|
    \leq
    \frac{C_\beta}{w(B(\mathbf{x},d(\mathbf{x},\mathbf{y})))}
    \frac{\|\mathbf{y}'-\mathbf{y}\|}
         {\|\mathbf{x}-\mathbf{y}\|}.
\end{equation}
All the assumptions of
Proposition~\ref{prop:dunkl-cz-criterion} are satisfied
with $\varepsilon=1$.
{This proves~\eqref{eq:ordinary-riesz-bound_p}
and~\eqref{eq:weak(1.1)}.}
\end{proof}

\begin{proof}[Proof of Corollary~\ref{cor:ordinary-derivatives-lp}]
Let $f\in\mathcal S(\mathbb R^N)$. By Lemma \ref{Delta_p_closed} there is a sequence  $f^{\{n\}}\in\mathcal D$ such that 
\[
    \lim_{n\to\infty}
    \left(
        \|f-f^{\{n\}}\|_{L^p(dw)}
        +
        \|(-\Delta_k)^{|\beta|/2}f
        -(-\Delta_k)^{|\beta|/2}f^{\{n\}}\|_{L^p(dw)}
    \right)=0.
\]
Applying~\eqref{eq:ordinary-riesz-bound_p}, we obtain
\[
    \|\partial^\beta(f^{\{n\}}-f^{\{\ell\}})\|_{L^p(dw)}
    \leq C_{\beta,p}
    \|(-\Delta_k)^{|\beta|/2}
        (f^{\{n\}}-f^{\{\ell\}})\|_{L^p(dw)}.
\]
Thus $(\partial^\beta f^{\{n\}})$ is a Cauchy sequence
in $L^p(dw)$. Since $f^{\{n\}}\to f$ in $L^p(dw)$,
Lemma~\ref{lem:closability-lp} identifies its limit
with $\partial^\beta f$. Consequently,
\begin{align*}
    \|\partial^\beta f\|_{L^p(dw)}
    &=
    \lim_{n\to\infty}
    \|\partial^\beta f^{\{n\}}\|_{L^p(dw)}\leq
    C_{\beta,p}\lim_{n\to\infty}
    \|(-\Delta_k)^{|\beta|/2}f^{\{n\}}\|_{L^p(dw)}
    =
    C_{\beta,p}\|(-\Delta_k)^{|\beta|/2}f\|_{L^p(dw)}.
\end{align*}

Moreover, for every $f\in\mathcal S(\mathbb R^N)$,
the functions $f^{\{n\}}\in\mathcal D$ satisfy
\[
    \|f^{\{n\}}-f\|_{L^p(dw)}
    +
    \|\partial^\beta f^{\{n\}}-\partial^\beta f\|_{L^p(dw)}
    \longrightarrow0.
\]

Since $\mathcal D\subseteq\mathcal S(\mathbb R^N)$,
the two closures coincide.

Finally, let
$f\in\operatorname{Dom}_p((-\Delta_k)^{|\beta|/2})$.
By~\eqref{eq:fractional-domain-approximation},
there are $f_j\in\mathcal S(\mathbb R^N)$ such that
\[
    f_j\longrightarrow f,
    \qquad
    (-\Delta_k)^{|\beta|/2}f_j
    \longrightarrow(-\Delta_k)^{|\beta|/2}f
    \quad\text{in }L^p(dw).
\]
The estimate just proved shows that
$(\partial^\beta f_j)$ is Cauchy in $L^p(dw)$.
The closedness of $\partial^\beta$ gives
$f\in\operatorname{Dom}_p(\partial^\beta)$.
Passing to the limit proves
\eqref{eq:ordinary-derivatives-lp} for $f$.
\end{proof}

\section{An embedding of Sobolev spaces}\label{sec:embeddings}

Recall the definitions of $H_{\Delta_k}^{m,p}$ and
$W_{k,\partial}^{m,p}$ in~\eqref{eq:dunkl-sobolev-space-lp}
and~\eqref{eq:weighted-sobolev-norm}, respectively.
The following embedding is a consequence of
Corollary~\ref{cor:ordinary-derivatives-lp}.

\begin{theorem}\label{thm:sobolev-inclusion}
Let $k\geq0$ be a multiplicity function, let $1<p<\infty$,
and let $m\geq1$ be an integer. Then
\[
    H_{\Delta_k}^{m,p}\hookrightarrow W_{k,\partial}^{m,p}.
\]
More precisely, there is a constant $C_{m,p}>0$ such that
\[
    \|f\|_{W_{k,\partial}^{m,p}}
    \leq C_{m,p}\|f\|_{H_{\Delta_k}^{m,p}},
    \qquad f\in H_{\Delta_k}^{m,p}.
\]
\end{theorem}

\begin{proof}
Let $u\in\mathcal S(\mathbb R^N)$ and $1\leq j\leq m$.
For $t>0$ and $1/2\leq\|\xi\|\leq2$, we have
\[
    \frac{\|t\xi\|^j}{(1+\|t\xi\|^2)^{m/2}}
    =
    \frac{t^j}{(1+t^2)^{m/2}}\,
    \|\xi\|^j
    \left(\frac{1+t^2}{1+t^2\|\xi\|^2}\right)^{m/2}.
\]
The first factor is bounded by one, and the remaining
factors and their derivatives in $\xi$ of every fixed order
are bounded uniformly in $t$. Thus the symbol $\|\xi\|^j(1+\|\xi\|^2)^{-m/2}$ satisfies
\eqref{eq:multiplier-annulus}. Applying the corresponding
multiplier to $(I-\Delta_k)^{m/2}u$, we obtain
\[
    \|(-\Delta_k)^{j/2}u\|_{L^p(dw)}
    \leq C_{j,m,p}\|(I-\Delta_k)^{m/2}u\|_{L^p(dw)}.
\]
Consequently, by~\eqref{eq:ordinary-derivatives-lp},
for $1\leq|\beta|\leq m$ we obtain
\[
    \|\partial^\beta u\|_{L^p(dw)}
    \leq C_{\beta,p}\|(-\Delta_k)^{|\beta|/2}u\|_{L^p(dw)}
    \leq C_{\beta,m,p}\|u\|_{H_{\Delta_k}^{m,p}}.
\]
For $\beta=0$, the same estimate follows from
\eqref{comparison} with $s=m$.
Summing the $p$-th powers and using~\eqref{eq:weighted-sobolev-norm},
we get
\begin{equation}\label{eq:sobolev-schwartz}
    \|u\|_{W_{k,\partial}^{m,p}}
    \leq C_{m,p}\|u\|_{H_{\Delta_k}^{m,p}},
    \qquad u\in\mathcal S(\mathbb R^N).
\end{equation}

Let $f\in H_{\Delta_k}^{m,p}$ and choose
$u_n\in\mathcal S(\mathbb R^N)$ such that
$u_n\to f$ in $H_{\Delta_k}^{m,p}$.
By~\eqref{eq:sobolev-schwartz}, $(u_n)$ is Cauchy in
$W_{k,\partial}^{m,p}$. Since both spaces embed continuously
into $L^p(dw)$, its limit in $W_{k,\partial}^{m,p}$ is $f$.
Passing to the limit in~\eqref{eq:sobolev-schwartz}
proves the assertion.
\end{proof}

\section{Failure of the reverse inclusion}\label{sec:failure}

The embedding in Theorem~\ref{thm:sobolev-inclusion}
need not be an equality. For every nonempty reduced root
system, every integer $m\geq1$, and every $1<p<\infty$,  we   choose a multiplicity
function for which the reverse inclusion fails.

\begin{theorem}\label{thm:sobolev-strict}
Let $R$ be a nonempty reduced root system, let $m\geq1$
be an integer, and let $1<p<\infty$.
Fix a $G$-orbit $\mathcal O\subseteq R$
and assume that
\[
    k(\alpha)=\frac{mp-1}{2},
    \qquad \alpha\in\mathcal O.
\]
The multiplicities on the remaining root orbits may be
arbitrary nonnegative numbers. Then
\[
    H^{m,p}_{\Delta_k}\subsetneq W_{k,\partial}^{m,p}.
\]
\end{theorem}

\begin{proof}
By Theorem~\ref{thm:sobolev-inclusion}, it remains to prove
that $W_{k,\partial}^{m,p}\not\subseteq H^{m,p}_{\Delta_k}$. We will construct
$f_n\in C_c^\infty(\mathbb R^N)$ such that
\begin{equation}\label{eq:small-W}
    \|f_n\|_{W_{k,\partial}^{m,p}}\leq Cn^{1/p-1},
\end{equation}
whereas
\begin{equation}\label{eq:large-H}
    \|f_n\|_{H^{m,p}_{\Delta_k}}\geq cn^{1/p}
\end{equation}
for all sufficiently large $n$.

\textbf{Step 1 - construction of $(f_n)$}. Fix $\alpha\in\mathcal O$ and set
$\nu=\alpha/\|\alpha\|$. Choose
$\mathbf{x}_0\in\alpha^\perp$ such that
$\mathbf{x}_0$ belongs to no other reflection hyperplane and
\[
    \operatorname{Stab}_G(\mathbf{x}_0)
    =\{1,\sigma_\alpha\}.
\]
To justify this choice, note that, for
$\sigma\notin\{1,\sigma_\alpha\}$,
$\operatorname{Fix}(\sigma)\cap\alpha^\perp$
is a proper linear subspace of $\alpha^\perp$, that is $\operatorname{Fix}(\sigma)\cap\alpha^\perp \subsetneq \alpha^\perp$ .
Indeed, an orthogonal transformation fixing
$\alpha^\perp$ pointwise is either the identity or
$\sigma_\alpha$. Thus it is enough to exclude finitely many
proper linear subspaces of $\alpha^\perp$.
For $N=1$, we take $\mathbf{x}_0=0$.

Choose $b>0$ sufficiently small that the distinct closed
balls in the $G$-orbit of $B(\mathbf{x}_0,b)$ are disjoint,
and each such closed ball meets only the reflection
hyperplane passing through its centre. We may also assume
that $b<1$. The ball $B(\mathbf{x}_0,b)$ is invariant under
$\sigma_\alpha$.

Write $\mathbf{x}=\mathbf{z}+u\nu$, where
$\mathbf{z}\in\alpha^\perp$ and $u\in\mathbb R$.
Since $\nu=\alpha/\|\alpha\|$, we have
$\langle\mathbf{x},\alpha\rangle=u\|\alpha\|$.
Using $k(\alpha)=k(-\alpha)=(mp-1)/2$, we obtain
\[
    w(\mathbf{z}+u\nu)
    =
    \|\alpha\|^{mp-1}|u|^{mp-1}
    \prod_{\substack{\gamma\in R\setminus\{\alpha,-\alpha\}\\
                     k(\gamma)>0}}
    |\langle\mathbf{z}+u\nu,\gamma\rangle|^{k(\gamma)}.
\]
Since $R$ is reduced, $\gamma^\perp\neq\alpha^\perp$
for every $\gamma\in R\setminus\{\alpha,-\alpha\}$.
By the choice of $b$, these hyperplanes do not meet
$\overline{B(\mathbf{x}_0,b)}$. Thus the product on the
right is smooth in a neighbourhood of this closed ball
and is bounded above and below there by positive constants. Multiplying these bounds
by $\|\alpha\|^{mp-1}|u|^{mp-1}$,
we obtain
\begin{equation}\label{eq:local-weight-sob}
    c|u|^{mp-1}
    \leq w(\mathbf{z}+u\nu)
    \leq C|u|^{mp-1},
    \qquad \mathbf{z}+u\nu\in B(\mathbf{x}_0,b).
\end{equation}
In particular, the density vanishes when $u=0$;
the positive lower bound above concerns only the product
of the remaining root factors.

Choose a nonzero nonnegative smooth function $\psi$ on the hyperplane 
$\alpha^\perp$ such that $\psi(\mathbf{z})=0$ whenever
$\|\mathbf{z}-\mathbf{x}_0\|\geq b/4$.
If $\psi(\mathbf{z})\neq0$ and $|u|\leq b/4$, then
\[
    \|\mathbf{z}+u\nu-\mathbf{x}_0\|
    \leq \|\mathbf{z}-\mathbf{x}_0\|+|u|
    <b/2.
\]
Thus the functions constructed below will be supported
inside $B(\mathbf{x}_0,b)$ once their normal variable $u$
is restricted to $|u|<b/4$.
For $N=1$, there is no tangential variable and we take $\psi=1$.
Fix a nonzero nonnegative function
$\chi\in C_c^\infty((1,3))$. For sufficiently large $n$, define
\[
    F_n(u)
    =
    \begin{cases}
    \operatorname{sgn}(u)
    \chi\bigl(n^{-1}\log(1/|u|)\bigr),&u\neq0,\\
    0,&u=0,
    \end{cases}
    \qquad
    f_n(\mathbf{z}+u\nu)=\psi(\mathbf{z})F_n(u).
\]
The support of $F_n$ is contained in
$\{u:e^{-3n}<|u|<e^{-n}\}$.
In particular, for $e^{-n}<b/4$, the function $f_n$
belongs to $C_c^\infty(\mathbb R^N)$ and is supported
in $B(\mathbf{x}_0,b)$.

\begin{figure}[ht]
\centering
\begin{tikzpicture}[
    scale=1.4,
    positive/.style={
        fill=black!65,
        draw=black!85,
        line width=0.6pt
    },
    negative/.style={
        fill=black!20,
        draw=black!55,
        line width=0.6pt
    }
]

% Reflection hyperplanes of A_2.
\draw[gray!65]
    (0:3.3) -- (180:3.3);
\node[right] at (0:3.3) {$\alpha^\perp$};

\draw[gray!65]
    (60:3.3) -- (240:3.3);

\draw[gray!80]
    (120:3.3) -- (300:3.3);
\node[above left] at (120:3.3) {$\sigma(\alpha^\perp)$};

% The root alpha.
\draw[->,>=stealth,thick]
    (0,0) -- (0,{sqrt(2)})
    node[right,inner sep=3pt] {$\alpha$};

% Apply the rotation sigma through 120 degrees
% to the ball and both components of the support.
\begin{scope}[rotate=120]

    \draw[densely dashed,gray!75]
        (2,0) circle (0.78);

    \path[positive]
        (1.52,0.15) rectangle (2.48,0.34);
    \path[negative]
        (1.52,-0.34) rectangle (2.48,-0.15);

    \fill (2,0) circle (0.025);
    \coordinate (centre) at (2,0);

    % Image of the tangential support.
    \draw[gray!80]
        (1.52,-0.47) -- (1.52,-0.53)
        -- (2.48,-0.53) -- (2.48,-0.47);
    \coordinate (tangential) at (2,-0.58);

\end{scope}

\fill (2,0) circle (0.025);
\node[below,inner sep=3pt] at (2,0) {$\mathbf{x}_0$};

% Labels remain horizontal.
\node[below left,inner sep=3pt] at (centre)
    {$\sigma(\mathbf{x}_0)$};

\node[above left] at (-1.55,2.35)
    {$B(\sigma(\mathbf{x}_0),b)$};

\node[right,inner sep=2pt] at (tangential)
    {$\sigma(\operatorname{supp}\psi)$};

\fill (0,0) circle (0.025);
\node[below left] at (0,0) {$\mathbf{0}$};

\end{tikzpicture}
\caption{A schematic illustration of the support of
$f_n\circ\sigma^{-1}$ in the $A_2$ setting, where
$\sigma$ is the rotation through $120^\circ$.
The vertical vector $\alpha$ is perpendicular to
the reflection hyperplane $\alpha^\perp$.
The dark grey and light grey regions represent the closures
of the sets where $f_n\circ\sigma^{-1}$ is positive
and negative, respectively.
Both regions approach $\sigma(\alpha^\perp)$ as
$n\to\infty$.
The normal scale is enlarged for clarity.}
\label{fig:sobolev-counterexample-support}
\end{figure}
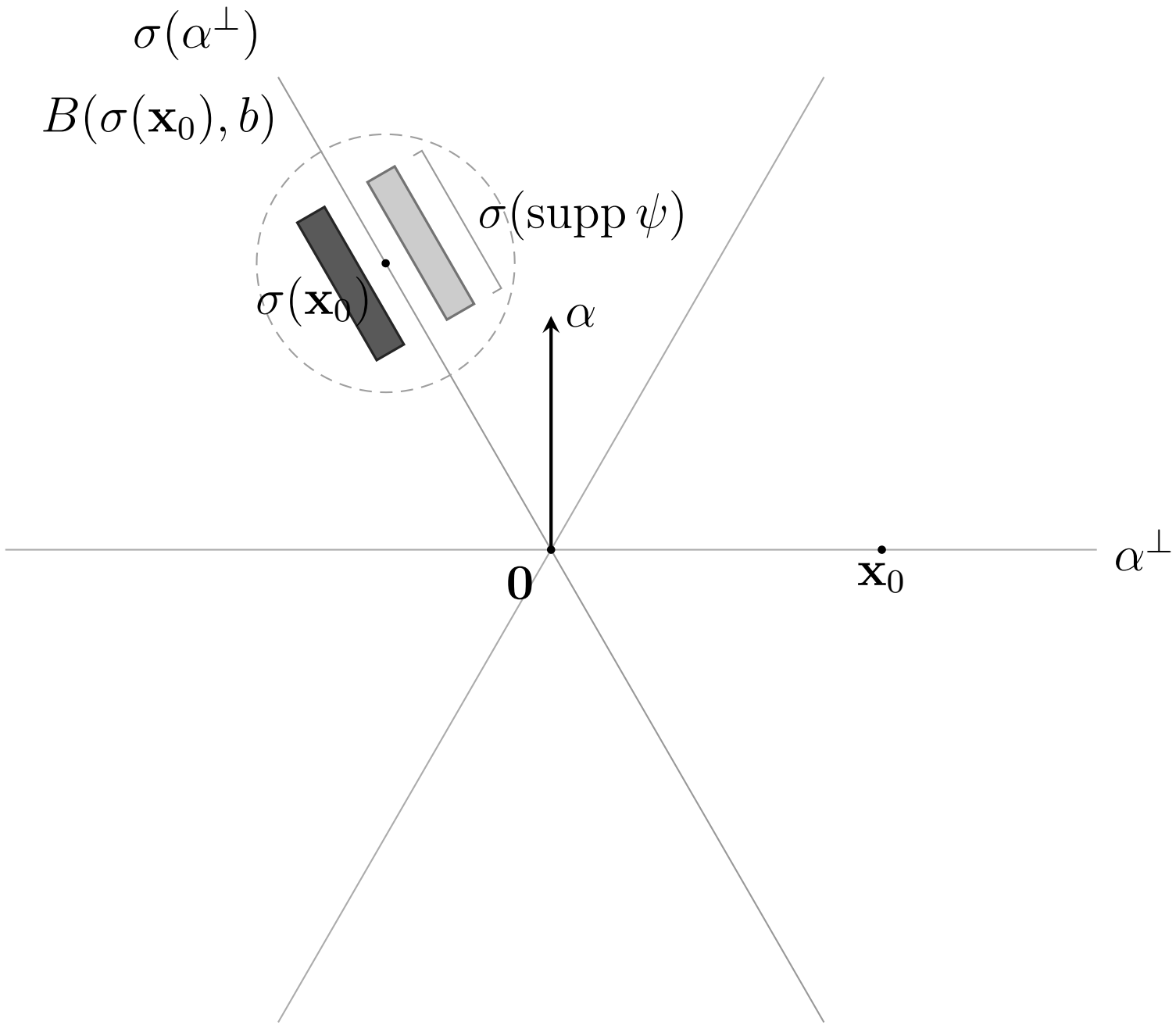

\textbf{Step 2 - proof of}~\eqref{eq:small-W}.
For $u>0$, we have
$F_n(u)=\chi(n^{-1}\log(1/u))$. By the chain rule,
\[
    F_n'(u)
    =
    -\frac{1}{nu}\chi'\bigl(n^{-1}\log(1/u)\bigr)
\]
and
\[
    F_n''(u)
    =
    \frac{1}{nu^2}\chi'\bigl(n^{-1}\log(1/u)\bigr)
    +
    \frac{1}{n^2u^2}\chi''\bigl(n^{-1}\log(1/u)\bigr).
\]
More generally, for every integer $q\geq1$,
\begin{equation}\label{eq:Fn-exact}
    F_n^{(q)}(u)
    =
    (-1)^q u^{-q}
    \sum_{\ell=1}^q
    c_{q,\ell}n^{-\ell}
    \chi^{(\ell)}\bigl(n^{-1}\log(1/u)\bigr),
    \qquad u>0,
\end{equation}
where the constants $c_{q,\ell}$ depend only on $q$ and $\ell$.
Indeed, the formula for $q=1$ holds with $c_{1,1}=1$,
and the induction step follows from
\begin{align*}
    &\frac{d}{du}
    \left(
    u^{-q}\chi^{(\ell)}\bigl(n^{-1}\log(1/u)\bigr)
    \right)=
    -u^{-q-1}
    \left(
    q\chi^{(\ell)}\bigl(n^{-1}\log(1/u)\bigr)
    +\frac1n
    \chi^{(\ell+1)}\bigl(n^{-1}\log(1/u)\bigr)
    \right).
\end{align*}

By~\eqref{eq:Fn-exact} and the boundedness of the derivatives
of $\chi$, we have
\[
    |F_n^{(q)}(u)|\leq C_qn^{-1}u^{-q},
    \qquad u>0,\quad 1\leq q\leq m.
\]
Since $F_n$ is odd,
$F_n^{(q)}(-u)=(-1)^{q+1}F_n^{(q)}(u)$.
Thus the same bound holds for $u<0$, with $u$ replaced
by $|u|$. Moreover, all these derivatives vanish unless
$e^{-3n}<|u|<e^{-n}$.

For the derivative of order $m$, we therefore obtain
\begin{align*}
    \int_{\mathbb R}|F_n^{(m)}(u)|^p|u|^{mp-1}\,du
    &=
    2\int_0^\infty|F_n^{(m)}(u)|^pu^{mp-1}\,du\leq
    Cn^{-p}\int_{e^{-3n}}^{e^{-n}}u^{-mp}u^{mp-1}\,du\\
    &=
    Cn^{-p}\int_{e^{-3n}}^{e^{-n}}\frac{du}{u}
    \leq Cn^{1-p}.
\end{align*}
For every integer $1\leq q<m$, the exponent $p(m-q)-1$ is greater
than $-1$, so
\begin{align*}
    \int_{\mathbb R}|F_n^{(q)}(u)|^p|u|^{mp-1}\,du
    &\leq
    Cn^{-p}\int_{e^{-3n}}^{e^{-n}}u^{p(m-q)-1}\,du\leq
    Cn^{-p}\int_0^{e^{-n}}u^{p(m-q)-1}\,du
    \leq Cn^{-p}e^{-p(m-q)n}.
\end{align*}
Finally, $|F_n|\leq\|\chi\|_\infty$, whence
\[
    \int_{\mathbb R}|F_n(u)|^p|u|^{mp-1}\,du
    \leq C\int_0^{e^{-n}}u^{mp-1}\,du
    \leq Ce^{-mpn}.
\]

Choose orthonormal coordinates on $\alpha^\perp$.
In the coordinates $(\mathbf{z},u)$, we have
\[
    \partial_{\mathbf{z}}^\delta\partial_u^q
    f_n(\mathbf{z}+u\nu)
    =
    \partial_{\mathbf{z}}^\delta\psi(\mathbf{z})F_n^{(q)}(u).
\]
Since the support of $f_n$ lies in $B(\mathbf{x}_0,b)$,
estimate~\eqref{eq:local-weight-sob} gives
\begin{align*}
    \|\partial_{\mathbf{z}}^\delta\partial_u^q
    f_n\|_{L^p(dw)}^p
    &\leq
    C\left(
    \int_{\alpha^\perp}
    |\partial_{\mathbf{z}}^\delta\psi(\mathbf{z})|^p
    \,d\mathbf{z}
    \right)
    \left(
    \int_{\mathbb R}
    |F_n^{(q)}(u)|^p|u|^{mp-1}\,du
    \right)\leq C_{\delta,q}n^{1-p},
    \qquad |\delta|+q\leq m.
\end{align*}
For $N=1$, the tangential factor is omitted.
The change from $(\mathbf{z},u)$ to Cartesian coordinates
is orthogonal and independent of $n$. Hence every
$\partial^\beta f_n$, $|\beta|\leq m$, is a finite linear
combination, with fixed coefficients, of the derivatives
estimated above. By~\eqref{eq:weighted-sobolev-norm},
\[
    \|f_n\|_{W_{k,\partial}^{m,p}}^p
    =
    \sum_{|\beta|\leq m}
    \|\partial^\beta f_n\|_{L^p(dw)}^p
    \leq Cn^{1-p},
\]
which proves~\eqref{eq:small-W}.

\textbf{Step 3 - proof of~\eqref{eq:large-H} - one-dimensional model}. We next prove~\eqref{eq:large-H}. We begin with the
one-dimensional Dunkl operator
\[
    \mathcal TF(u)
    =
    F'(u)+\frac{mp-1}{2}
    \frac{F(u)-F(-u)}{u}.
\]
If $F$ is even, then $\mathcal TF=F'$ is odd.
If $F$ is odd, then
\[
    \mathcal TF(u)=F'(u)+(mp-1)\frac{F(u)}u
\]
is even. Thus each application of $\mathcal T$ changes
the parity of the function.

For $u>0$, the chain rule gives
\begin{align*}
    &\frac{d}{du}
    \left(u^{-j}h\bigl(n^{-1}\log(1/u)\bigr)\right)=
    u^{-j-1}\left(
    -j h\bigl(n^{-1}\log(1/u)\bigr)
    -\frac1n h'\bigl(n^{-1}\log(1/u)\bigr)
    \right).
\end{align*}
Starting with the odd function $F_n$, we therefore obtain,
after $m$ applications of $\mathcal T$,
\begin{equation}\label{eq:T-product}
    \mathcal T^mF_n(u)
    =
    u^{-m}\left(
    c_m\chi\bigl(n^{-1}\log(1/u)\bigr)
    +
    \sum_{\ell=1}^m
    c_{m,\ell}n^{-\ell}
    \chi^{(\ell)}\bigl(n^{-1}\log(1/u)\bigr)
    \right),
    \qquad u>0,
\end{equation}
where the coefficients depend only on $m$ and $p$.

To determine $c_m$, consider at each step the term in
which $\chi$ is not differentiated. After $j$ applications,
the power of $u$ is $u^{-j}$, and the parity is odd
for even $j$ and even for odd $j$. The next application
therefore multiplies this term by $mp-1-j$ when $j$
is even and by $-j$ when $j$ is odd. Consequently,
\[
    c_m
    =
    \prod_{\substack{0\leq j<m\\j\ {\rm even}}}(mp-1-j)
    \prod_{\substack{0\leq j<m\\j\ {\rm odd}}}(-j)
    \neq0.
\]
Indeed, $mp-1-j\geq m(p-1)>0$ for $0\leq j<m$,
whereas each odd index in the second product is positive.
Every differentiation of $\chi$ introduces a factor
$n^{-1}$, which also explains the remaining terms
in~\eqref{eq:T-product}.

Substituting $v=n^{-1}\log(1/u)$, we obtain
\begin{align*}
    \int_0^\infty|\mathcal T^mF_n(u)|^pu^{mp-1}\,du
    &=
    n\int_{\mathbb R}
    \left|c_m\chi(v)
    +\sum_{\ell=1}^m c_{m,\ell}n^{-\ell}
    \chi^{(\ell)}(v)\right|^p\,dv.
\end{align*}
Since
\[
    \left\|
    \sum_{\ell=1}^m c_{m,\ell}n^{-\ell}\chi^{(\ell)}
    \right\|_{L^p(\mathbb R)}
    \leq \frac Cn,
\]
the triangle inequality implies
\[
    \left\|
    c_m\chi+
    \sum_{\ell=1}^m c_{m,\ell}n^{-\ell}\chi^{(\ell)}
    \right\|_{L^p(\mathbb R)}
    \geq
    |c_m|\|\chi\|_{L^p(\mathbb R)}-\frac Cn
    \geq \frac{|c_m|}{2}\|\chi\|_{L^p(\mathbb R)}
\]
for all sufficiently large $n$.
Thus
\[
    \int_0^\infty|\mathcal T^mF_n(u)|^pu^{mp-1}\,du
    \geq cn.
\]
The support of $\mathcal T^mF_n$ is contained in the
same two intervals as the support of $F_n$.
Hence $\psi(\mathbf{z})\mathcal T^mF_n(u)$ is supported
in $B(\mathbf{x}_0,b)$. By~\eqref{eq:local-weight-sob}
and $\psi\neq0$, it follows that
\begin{equation}\label{eq:principal-large}
    \|\psi\,\mathcal T^mF_n\|_{L^p(B(\mathbf{x}_0,b),dw)}
    \geq cn^{1/p}.
\end{equation}
For $N=1$, the tangential factor   $\psi$ is omitted.

\textbf{Step 4 -- proof of~\eqref{eq:large-H}.}
We compare $T_\nu^mf_n$ with
$\psi(\mathbf{z})\mathcal T^mF_n(u)$ on
$B(\mathbf{x}_0,b)$.

Recall that the distinct balls $B(\sigma(\mathbf{x}_0),b)$,
$\sigma\in G$, have disjoint closures. Each such ball
meets only the hyperplane $\sigma(\alpha^\perp)$.
For $\mathbf{x}\in B(\sigma(\mathbf{x}_0),b)$, its
distance from this hyperplane is
$|\langle\mathbf{x},\sigma(\nu)\rangle|$.
These distances are preserved by the action of $G$:
\[
    |\langle\tau(\mathbf{x}),\tau\sigma(\nu)\rangle|
    =
    |\langle\mathbf{x},\sigma(\nu)\rangle|,
    \qquad \tau,\sigma\in G.
\]
If $\sigma(\mathbf{x}_0)=\tau(\mathbf{x}_0)$, then
$\tau^{-1}\sigma$ fixes $\mathbf{x}_0$. By the choice
of $\mathbf{x}_0$, we have
$\tau^{-1}\sigma\in\{1,\sigma_\alpha\}$.
Since $\sigma_\alpha(\nu)=-\nu$, it follows that
$\sigma(\nu)=\tau(\nu)$ or $\sigma(\nu)=-\tau(\nu)$.
Consequently,
\[
    |\langle\mathbf{x},\sigma(\nu)\rangle|
    =
    |\langle\mathbf{x},\tau(\nu)\rangle|.
\]
Thus, the distance formula is the same for any two
elements of $G$ that give the same ball.

We first describe the action of $T_\nu$ on these balls.
On $B(\sigma(\mathbf{x}_0),b)$, its only reflection term
with a vanishing denominator is
\[
    \frac{mp-1}{2}
    \langle\nu,\sigma(\nu)\rangle
    \frac{
    g(\mathbf{x})
    -g(\sigma\circ \sigma_\alpha \circ \sigma^{-1}(\mathbf{x}))
    }{\langle\mathbf{x},\sigma(\nu)\rangle}.
\]
The reflection $\sigma\sigma_\alpha\sigma^{-1}$  (see \eqref{eq:G-acts})  
preserves the ball $B(\sigma(\mathbf x_0), b)$. All the other reflection terms
have smooth coefficients whose derivatives are bounded
on its closure. These terms may involve values of $g$
in other balls, but they introduce no singular denominator
there.

In particular, on the original ball,
\begin{align*}
    T_\nu g(\mathbf{x})
    &=
    \partial_\nu g(\mathbf{x})
    +
    \frac{mp-1}{2}
    \frac{g(\mathbf{x})-g(\sigma_\alpha(\mathbf{x}))}
    {\langle\mathbf{x},\nu\rangle}+
    \sum_{\substack{\gamma\in R\\
                    \gamma^\perp\neq\alpha^\perp}}
    \frac{k(\gamma)}{2}
    \frac{\langle\gamma,\nu\rangle}
    {\langle\gamma,\mathbf{x}\rangle}
    \bigl(g(\mathbf{x})-g(\sigma_\gamma(\mathbf{x}))\bigr).
\end{align*}
The first two terms, applied to a function of the form
$\psi(\mathbf{z})F(u)$, give
$\psi(\mathbf{z})\mathcal TF(u)$.

For an integer $q\geq1$,
$T_\nu^q$ denotes the $q$-fold composition of $T_\nu$
with itself. We claim that, for $1\leq q\leq m$ and every fixed
multi-index $\delta$,
\begin{equation}\label{eq:local-order}
\begin{split}
    \left|
    \partial_{\mathbf{x}}^\delta
    \left(
    T_\nu^qf_n(\mathbf{x})
    -\psi(\mathbf{z})\mathcal T^qF_n(u)
    \right)
    \right|
    &\leq C_{q,\delta}|u|^{-q+1-|\delta|},
    \\
    &\hspace{-35mm}
    \mathbf{x}=\mathbf{z}+u\nu\in B(\mathbf{x}_0,b),
    \quad u\neq0.
\end{split}
\end{equation}
On every other ball, we claim that
\begin{equation}\label{eq:other-balls}
    |\partial^\delta T_\nu^qf_n(\mathbf{x})|
    \leq
    C_{q,\delta}
    |\langle\mathbf{x},\sigma(\nu)\rangle|^{-q+1-|\delta|},
    \qquad
    \mathbf{x}\in B(\sigma(\mathbf{x}_0),b),
\end{equation}
whenever $\sigma(\mathbf{x}_0)\neq\mathbf{x}_0$
and $\langle\mathbf{x},\sigma(\nu)\rangle\neq0$.
All constants are independent of $n$.

For $0\leq q\leq m$, set
\[
    h_{n,q}(\mathbf{z}+u\nu)
    =
    \psi(\mathbf{z})\mathcal T^qF_n(u).
\]
These are smooth functions supported in $B(\mathbf{x}_0,b)$,
and $h_{n,0}=f_n$. Thus~\eqref{eq:local-order}
and~\eqref{eq:other-balls} are equivalent to the single estimate
\begin{equation}\label{eq:remainder-orbit}
    |\partial^\delta(T_\nu^qf_n-h_{n,q})(\mathbf{x})|
    \leq
    C_{q,\delta}
    |\langle\mathbf{x},\sigma(\nu)\rangle|^{-q+1-|\delta|},
\end{equation}
for $1\leq q \leq m$, $\sigma\in G$, and
$\mathbf{x}\in B(\sigma(\mathbf{x}_0),b)$ with
$\langle\mathbf{x},\sigma(\nu)\rangle\neq0$.
We prove this estimate using the identity
\begin{equation}\label{eq:remainder-recursion}
    T_\nu^{q+1}f_n-h_{n,q+1}
    =
    T_\nu(T_\nu^qf_n-h_{n,q})
    +(T_\nu h_{n,q}-h_{n,q+1}).
\end{equation}

First, the same differentiation as in~\eqref{eq:T-product}
gives
\begin{equation}\label{eq:principal-derivatives}
    |\partial^\delta h_{n,q}(\mathbf{z}+u\nu)|
    \leq C_{q,\delta}|u|^{-q-|\delta|},
    \qquad u\neq0,\quad 0\leq q\leq m.
\end{equation}
The constants are independent of $n$, since each
differentiation of $\chi(n^{-1}\log(1/|u|))$
introduces a factor $n^{-1}\leq1$.

By the definition of $\mathcal T$, the ordinary derivative
and the reflection term corresponding to $\alpha^\perp$
satisfy
\[
    \partial_\nu h_{n,q}(\mathbf{x})
    +
    \frac{mp-1}{2}
    \frac{h_{n,q}(\mathbf{x})
    -h_{n,q}(\sigma_\alpha(\mathbf{x}))}
    {\langle\mathbf{x},\nu\rangle}
    =
    h_{n,q+1}(\mathbf{x}).
\]
Consequently,
\begin{equation}\label{eq:principal-error}
\begin{split}
    T_\nu h_{n,q}(\mathbf{x})-h_{n,q+1}(\mathbf{x})
    =
    \sum_{{\gamma\in R\ , \
                    \gamma^\perp\neq\alpha^\perp}}
    \frac{k(\gamma)}{2}\frac{\langle\gamma,\nu\rangle}
    {\langle\gamma,\mathbf{x}\rangle}
    \bigl(
    h_{n,q}(\mathbf{x})
    -h_{n,q}(\sigma_\gamma(\mathbf{x}))
    \bigr).
\end{split}
\end{equation}
For each $\gamma$ in this sum, the corresponding term
is supported in
\[
    B(\mathbf{x}_0,b)\cup
    B(\sigma_\gamma(\mathbf{x}_0),b).
\]
The denominator $\langle\gamma,\mathbf{x}\rangle$
is bounded away from zero on the closures of both balls.
For the first ball this follows from the choice of $b$;
for the second, it follows from
\[
    |\langle\gamma,\sigma_\gamma(\mathbf{x})\rangle|
    =
    |\langle\gamma,\mathbf{x}\rangle|.
\]
Thus the coefficient and all its derivatives are bounded
on the support of this term, uniformly in $n$.

By Leibniz' rule,~\eqref{eq:principal-derivatives},
and preservation of the Euclidean distances under reflections,
we therefore obtain for $0 \leq q<m$,
\begin{equation}\label{eq:principal-error-bound}
    |\partial^\delta(T_\nu h_{n,q}-h_{n,q+1})(\mathbf{x})|
    \leq
    C_{q,\delta}
    |\langle\mathbf{x},\sigma(\nu)\rangle|^{-q-|\delta|}
\end{equation}
on every ball $B(\sigma(\mathbf{x}_0),b)$, away from
its reflection hyperplane.

We also need the following consequence of Leibniz' rule.
If a smooth function $g$ satisfies, on every orbit ball,
away from the hyperplane
$\sigma(\alpha^\perp)$,  \[ 
    |\partial^\delta g(\mathbf{x})|
    \leq C_\delta
    |\langle\mathbf{x},\sigma(\nu)\rangle|^{-a-|\delta|} \text{ for all }\delta \in \mathbb{N}_0^N
\]
for some $a\geq0$, then
\begin{equation}\label{eq:dunkl-order-bound}
    |\partial^\delta T_\nu g(\mathbf{x})|
    \leq C'_\delta
    |\langle\mathbf{x},\sigma(\nu)\rangle|^{-{a-1-|\delta|}} \text{ for all }\delta \in \mathbb{N}_0^N.
\end{equation}
Indeed, the ordinary derivative has this bound directly.
For the reflection term associated with
$\sigma(\alpha^\perp)$, derivatives of its reciprocal
denominator satisfy
\[
    \left|
    \partial^\lambda
    \frac{1}{\langle\mathbf{x},\sigma(\nu)\rangle}
    \right|
    \leq
    C_\lambda
    |\langle\mathbf{x},\sigma(\nu)\rangle|^{-1-|\lambda|}.
\]
Leibniz' rule gives the required exponent after combining
this estimate with the bounds for $g$ and its reflected
values. All other coefficients have bounded derivatives
on the closed ball. Their contributions satisfy
\eqref{eq:dunkl-order-bound} as well, since
$|\langle\mathbf{x},\sigma(\nu)\rangle|<b<1$.
The chain rule is applicable to reflected values because
reflections preserve the corresponding absolute normal
coordinate.

We can now prove~\eqref{eq:remainder-orbit}.
For $q=1$, it follows from $h_{n,0}=f_n$ and
\eqref{eq:principal-error-bound} with $q=0$.
Suppose that it holds for some $1\leq q<m$.
Applying~\eqref{eq:dunkl-order-bound} with $a=q-1$
to $T_\nu^qf_n-h_{n,q}$ gives
\[
    \left|
    \partial^\delta T_\nu(T_\nu^qf_n-h_{n,q})(\mathbf{x})
    \right|
    \leq
    C_{q,\delta}
    |\langle\mathbf{x},\sigma(\nu)\rangle|^{-q-|\delta|}.
\]
The second term  in the right-hand side of ~\eqref{eq:remainder-recursion}
has the same bound by~\eqref{eq:principal-error-bound}.
Hence~\eqref{eq:remainder-orbit} holds for $q+1$,
which completes the induction. Consequently, \eqref{eq:local-order} and \eqref{eq:other-balls} are established. 

We next use the support information.
Each $h_{n,q}$ is supported where
$\mathbf{z}\in\operatorname{supp}\psi$ and
$e^{-3n}\leq|u|\leq e^{-n}$.
Moreover,
\[
    \operatorname{supp}(T_\nu^qf_n)
    \subseteq
    \bigcup_{\tau\in G}\tau(\operatorname{supp}f_n).
\]
This follows inductively from the definition of $T_\nu$:
ordinary differentiation does not enlarge support,
and each reflection preserves the union on the right.
Since $\operatorname{supp}f_n\subset B(\mathbf{x}_0,b)$,
we have
\[
    \tau(\operatorname{supp}f_n)
    \subset B(\tau(\mathbf{x}_0),b),
    \qquad \tau\in G.
\]
If $\tau(\mathbf{x}_0)\neq\mathbf{x}_0$, the latter ball
is disjoint from $B(\mathbf{x}_0,b)$. Hence
\[
    B(\mathbf{x}_0,b)\cap
    \bigcup_{\tau\in G}\tau(\operatorname{supp}f_n)
    =
    \operatorname{supp}f_n
    \cup\sigma_\alpha(\operatorname{supp}f_n),
\]
because $\operatorname{Stab}_G(\mathbf{x}_0)
=\{1,\sigma_\alpha\}$.
Both sets on the right are contained in
\[
    \{\mathbf{z}+u\nu:
    e^{-3n}\leq|u|\leq e^{-n}\}.
\]

Taking $q=m$ and $\delta=0$ in~\eqref{eq:remainder-orbit},
and applying~\eqref{eq:local-weight-sob}, we obtain
\begin{align*}
    \|T_\nu^mf_n-h_{n,m}\|_{L^p(B(\mathbf{x}_0,b),dw)}^p
    &\leq
    C\int_0^{e^{-n}}
    u^{-p(m-1)}u^{mp-1}\,du=C\int_0^{e^{-n}}u^{p-1}\,du
    \leq Ce^{-pn}.
\end{align*}
Here the tangential sections of the fixed ball have
uniformly bounded measure.
Since $h_{n,m}=\psi\,\mathcal T^mF_n$,
estimate~\eqref{eq:principal-large} implies
\begin{align*}
    \|T_\nu^mf_n\|_{L^p(dw)}
    &\geq
    \|T_\nu^mf_n\|_{L^p(B(\mathbf{x}_0,b),dw)}\\
    &\geq
    \|h_{n,m}\|_{L^p(B(\mathbf{x}_0,b),dw)}
    -
    \|T_\nu^mf_n-h_{n,m}\|_{L^p(B(\mathbf{x}_0,b),dw)}\\
    &\geq cn^{1/p}-Ce^{-n}
    \geq c'n^{1/p}
\end{align*}
for all sufficiently large $n$.

Finally, the symbol
\[
    a(\xi)=
    \frac{(i\langle\nu,\xi\rangle)^m}
         {(1+\|\xi\|^2)^{m/2}}
\]
satisfies~\eqref{eq:multiplier-annulus}, as in the proof
of Theorem~\ref{thm:sobolev-inclusion}. Since
\[
    \mathcal F_k(T_\nu^mf_n)(\xi)
    =
    a(\xi)\mathcal F_k\bigl((I-\Delta_k)^{m/2}f_n\bigr)(\xi),
\]
the H\"ormander multiplier theorem for the Dunkl transform
gives
\[
    cn^{1/p}
    \leq \|T_\nu^mf_n\|_{L^p(dw)}
    \leq C_{m,p}\|(I-\Delta_k)^{m/2}f_n\|_{L^p(dw)}
    =C_{m,p}\|f_n\|_{H^{m,p}_{\Delta_k}}.
\]
This proves~\eqref{eq:large-H}.

Suppose now that $W_{k,\partial}^{m,p}\subseteq H_{\Delta_k}^{m,p}$,
as subsets of $L^p(dw)$ (see Subsection~\ref{subsec:weighted-sobolev}).
Then the continuous embedding
$H_{\Delta_k}^{m,p}\hookrightarrow W_{k,\partial}^{m,p}$
of Theorem~\ref{thm:sobolev-inclusion} is surjective.
By the bounded inverse theorem,
\[
    \|g\|_{H_{\Delta_k}^{m,p}}
    \leq C\|g\|_{W_{k,\partial}^{m,p}},
    \qquad g\in W_{k,\partial}^{m,p}.
\]
Taking $g=f_n$ and using~\eqref{eq:small-W}
and~\eqref{eq:large-H}, we obtain
$cn^{1/p}\leq Cn^{1/p-1}$ for all sufficiently large $n$.
This contradiction proves that the inclusion is strict.

\end{proof}

\section{Return to Velicu's question}\label{sec:return} We show by means of an example that the constant in \eqref{eq:nabla-nabla_k} for $p\ne 2$ cannot be taken as 1 in general. 
On $\mathbb R$ consider $k=1$ and $p=4/3$. Then 
\[dw(u)=|u|^2\, du, \quad \mathcal Tf(u)=f'(u)+(f(u)-f(-u))/u\]
Let, as above, $\chi$ be a nonzero smooth function supported in the interval $(1,3)$. Set $f_n(u)=\text{sgn}(u) |u|^{-5/4}\chi \big(n^{-1} \log (1/|u|)\big)$, $f_n(0)=0$. Then $f_n$ are smooth, compactly supported odd functions that vanish in a neighborhood of 0. For $u>0$, set $v=n^{-1}\log (1/u)$. We have 
\[f_n'(u)=|u|^{-9/4}\Big(-\frac{5}{4}\chi(v)-\frac{1}{n}\chi'(v)\Big),\quad \mathcal Tf_n(u)=|u|^{-9/4}\Big(\frac{3}{4}\chi(v)-\frac{1}{n}\chi'(v)\Big).\]
Since $f'_n$ and $\mathcal Tf_n$ are even functions, by using the change of variables, we obtain 
\[\| f_n'\|_{L^{4/3}(dw)}^{4/3}=2n\int_{-\infty}^\infty \Big|\frac{-5\chi(v)}{4} -\frac{\chi'(v)}{n} \Big|^{4/3}\, dv,\quad \| \mathcal Tf_n\|_{L^{4/3}(dw)}^{4/3}=2n\int_{-\infty}^\infty \Big|\frac{3\chi(v)}{4}-\frac{\chi'(v)}{n} \Big|^{4/3}\, dv.\]
Consequently,
\[
    \lim_{n\to\infty}
    \frac{\|f_n'\|_{L^{4/3}(dw)}}
         {\|\mathcal Tf_n\|_{L^{4/3}(dw)}}
    =
    \frac{(5/4)\|\chi\|_{L^{4/3}(\mathbb R)}}
         {(3/4)\|\chi\|_{L^{4/3}(\mathbb R)}}
    =\frac53.
\]
Thus, for $k=1$ and $p=4/3$, the constant
in~\eqref{eq:nabla-nabla_k} is at least $5/3$.

\end{document}